\documentclass[a4paper]{amsart}

\usepackage{amsfonts,amsmath,amssymb,amsthm}
\usepackage{cite}
\usepackage{esint}
\usepackage{xcolor}
\usepackage[colorlinks=true]{hyperref}
\usepackage[a4paper]{geometry}
\theoremstyle{plain}
\newtheorem{theorem}{Theorem}[section]

\newtheorem{lemma}[theorem]{Lemma}
\newtheorem{proposition}[theorem]{Proposition}

\theoremstyle{remark}
\newtheorem{remark}[theorem]{Remark}
\numberwithin{equation}{section}

\title[Sign-changing solutions for critical nonlinear Neumann]{Infinitely many sign-changing solutions for a nonlinear Neumann problem with critical exponents}

\author[L. Battaglia]{Luca Battaglia}
\address{Dipartimento di Matematica e Fisica, Università degli Studi Roma Tre, Largo S. Leonardo Murialdo 1, 00146 Roma, Italy}
\email{luca.battaglia@uniroma3.it}

\author[G. Vaira]{Giusi Vaira}
\address{Dipartimento di Matematica, Università degli Studi di Bari ``Aldo Moro'', via Edoardo Orabona 4, 70125 Bari, Italy}
\email{giusi.vaira@uniba.it}
\thanks{Work partially supported by
the MUR-PRIN-P2022YFAJH ``Linear and Nonlinear PDE's: New directions and Applications", by the MUR-PRIN-2022AKNSE ``Variational and Analytic aspects of Geometric PDEs", by the INdAM-GNAMPA project ``Fenomeni non lineari: problemi locali e non locali e loro applicazioni",  CUP E5324001950001}

\date{}

\begin{document}

\allowdisplaybreaks{}
\everymath{\displaystyle}

\begin{abstract}
We construct infinitely many finite-energy sign-changing solutions to the nonlinear Neumann problem
$$\left\{\begin{array}{ll}-\Delta u=\frac{N-2}{4(N-1)}K|u|^\frac4{N-2}u&\mbox{in }\mathbb R^N_+,\\-\partial_{x_N}u=\frac{N-2}2H|u|^\frac2{N-2}u&\mbox{on }\partial\mathbb R^N_+,\end{array}\right.$$
where $N\ge3$ and $K,H$ are constants satisfying $K>-N(N-1)\max\{H,0\}^2$. This is the equation for prescribing the scalar curvature and the mean curvature of the boundary in the half-space. The solutions consist of a positive bubble surrounded by $k$ negative half-bubbles which concentrate along a circle of $\partial\mathbb R^N_+$. To the best of our knowledge, this is the first existence result of sign-changing solutions to this problem for general $K,H$.
\end{abstract}


\maketitle

\section{Introduction}

We consider the problem
\begin{equation}\label{prob}
\left\{\begin{array}{ll}-\Delta u=\frac{N-2}{4(N-1)}K|u|^\frac4{N-2}u&\mbox{in }\mathbb R^N_+,\\-\partial_{x_N}u=\frac{N-2}2H|u|^\frac2{N-2}u&\mbox{on }\partial\mathbb R^N_+,\end{array}\right.\qquad\qquad u\in\mathcal D^{1,2}\left(\mathbb R^N_+\right),
\end{equation}
where $N\ge3$, $\mathbb R^N_+=\{x=(x_1,\dots,x_N)\in\mathbb R^N:\,x_N>0\}$ and $K,H\in\mathbb R$. Problem \eqref{prob} is the flat model of the \emph{boundary Yamabe problem}, which consists in finding, on a compact Riemannian manifold with boundary, a conformal metric with constant scalar curvature and constant mean curvature of the boundary. This problem was introduced by Escobar \cite{esc92a,esc92b} and has been extensively studied since then; see for instance \cite{a,hl,hl00} and the references therein. Solutions to \eqref{prob} are the natural blow-up profiles of sequences of solutions to the boundary Yamabe problem which concentrate at the boundary; therefore, a good understanding of the whole set of solutions to \eqref{prob} is relevant for the analysis of compactness and non-compactness phenomena.

\medskip

Positive solutions to \eqref{prob} are completely understood. Throughout the paper we assume
\begin{equation}\label{condhk}
K+N(N-1)\max\{H,0\}^2>0
\end{equation}
and we set
\begin{equation}\label{kappa}
\kappa:=K+N(N-1)H^2\ \ge\ K+N(N-1)\max\{H,0\}^2>0.
\end{equation}
Under \eqref{condhk}, the function
\begin{equation}\label{bubble}
U(x):=\left(\frac{2\sqrt{N(N-1)}}{K+|x-x_0|^2}\right)^\frac{N-2}2,\qquad\qquad x_0:=\left(0,\dots,0,-\sqrt{N(N-1)}H\right),
\end{equation}
is a positive solution to \eqref{prob}. Positive solutions to \eqref{prob} in $\mathcal D^{1,2}\left(\mathbb R^N_+\right)$ exist if and only if \eqref{condhk} holds, and in this case they are exactly the functions
$$U_{s,z}(x):=\frac1{s^\frac{N-2}2}U\left(\frac{x-z}s\right),\qquad\qquad s>0,\,z\in\partial\mathbb R^N_+.$$
Indeed, if $K\le0$ and $H\le0$, testing \eqref{prob} against $u$ gives $\int_{\mathbb R^N_+}|\nabla u|^2\le0$, hence $u\equiv0$. In all the other cases, the positive classical solutions were classified by Li and Zhu \cite{lz95} for $K>0$ (see also \cite{esc90,csf96}), by Ou \cite{ou96} and by Lou and Zhu \cite{lz99} for $K=0$, and by Tang, Wang and Zhu \cite{twz} for $K<0$: besides the functions $U_{s,z}$, the only positive solutions depend on $x_N$ alone, and they do not belong to $\mathcal D^{1,2}\left(\mathbb R^N_+\right)$. Moreover, these solutions are non-degenerate, in the sense that the solutions to the linearized problem at $U$ which decay at infinity like a negative power of $|x|$ are spanned by the $N$ functions generated by the invariances of the problem, namely
$$\partial_{x_1}U,\ \dots,\ \partial_{x_{N-1}}U\qquad\mbox{and}\qquad\frac{N-2}2U+x\cdot\nabla U.$$
This was proved in \cite[Lemma 2.1]{a11} for $K=0$, in \cite[Theorem 2.1]{cpv} for $K<0$ and in \cite[Lemma 2.1]{aw25} for $K>0$, in any dimension $N\ge3$. This non-degeneracy result plays a crucial role in our construction.

\medskip

Much less is known about sign-changing solutions. For the Yamabe equation
$$-\Delta u=\frac{N(N-2)}4|u|^\frac4{N-2}u\qquad\mbox{in }\mathbb R^N,$$
Ding \cite{ding86} proved the existence of infinitely many sign-changing solutions with finite energy, by applying the Ljusternik--Schnirelmann theory on $\mathbb S^N$ to spaces of functions which are invariant under suitable group actions. More explicit solutions were constructed by del Pino, Musso, Pacard and Pistoia \cite{dmpp11,dmpp13} by means of a Lyapunov--Schmidt reduction. The solutions in \cite{dmpp11} look like a positive bubble surrounded by $k$ negative bubbles, whose centers are placed at the vertices of a regular $k$-gon and whose concentration parameter satisfies
$$\mu_k\sim\frac c{k^2}\quad\mbox{if }N\ge4,\qquad\qquad\mu_k\sim\frac c{k^2\log^2k}\quad\mbox{if }N=3.$$
The non-degeneracy of these solutions was proved in \cite{mw15}; we also refer to \cite{wy10} for a related construction for the prescribed scalar curvature problem.

As far as problem \eqref{prob} is concerned, some particular cases can be deduced from known results. If $H=0$ and $K>0$, an even reflection with respect to $\{x_N=0\}$ transforms solutions to \eqref{prob} into solutions to the Yamabe equation in $\mathbb R^N$ which are even in $x_N$; since the polygon in \cite{dmpp11} can be chosen in $\{x_N=0\}$, the solutions of \cite{dmpp11} are even in $x_N$, and they give sign-changing solutions to \eqref{prob}. If $K=0$ and $H>0$, the harmonic extension turns \eqref{prob} into the critical equation
$$(-\Delta)^\frac12v=c_N|v|^\frac2{N-2}v\qquad\mbox{in }\mathbb R^{N-1}.$$
Infinitely many sign-changing solutions to this equation were obtained by variational methods in \cite{abr}, and by a construction in the spirit of \cite{dmpp11} in \cite{gm16}; by means of this correspondence, Almaraz and Wang \cite{aw22} obtained infinitely many sign-changing solutions to \eqref{prob} for $N\ge4$, together with energy bounds for sign-changing solutions. If $K>0$ and $H\ne0$, finite-energy solutions to \eqref{prob} correspond, through a stereographic projection, to solutions to the Yamabe problem on a spherical cap, which is contained in a hemisphere if and only if $H\ge0$; spherical caps play, for the boundary Yamabe problem, the role played by the round sphere for the Yamabe problem on closed manifolds \cite{hl00}. In this case, Clapp, Pellacci and Pistoia \cite{cpp26} proved that \eqref{prob} has infinitely many sign-changing solutions if $H\ge0$ and $N=5$ or $N\ge7$, and, in the same dimensions, at least $m$ sign-changing solutions if $H\ge-\beta_m\sqrt K$, where $(\beta_m)$ is a suitable decreasing sequence of positive numbers; their solutions are obtained by variational methods in spaces of functions which are equivariant with respect to suitable groups of isometries. We also refer to \cite{cpp25}, where least-energy sign-changing solutions to the corresponding problem on compact manifolds with boundary are obtained for $K>0$ and $H\ge0$, in dimension $N\ge7$ and in the presence of a non-umbilic boundary point, and to \cite{cpp26b}, where, under the same assumptions, a least-energy sign-changing solution is obtained for $K>0$ and $H<0$.

Hence, before the present work, infinitely many sign-changing solutions were known only for $H=0$ and $K>0$, for $K=0$ and $H>0$, and for $K>0$ and $H\ge0$ in dimensions $N=5$ and $N\ge7$. Nothing was known for $K<0$. For $H<0$, only the solutions of \cite{cpp26} under the restriction $H\ge-\beta_m\sqrt K$ were available, and the existence of sign-changing solutions for $H<0$ is explicitly mentioned as an open problem in \cite{cpp26}. Moreover, for $K,H\ne0$ the dimensions $N=3,4,6$ were not covered.

\medskip

For $\alpha>1$ we set
\begin{equation}\label{calpha}
\mathfrak c_{(\alpha)}:=\frac{\zeta(\alpha)}{2^{\alpha-1}\pi^\alpha},\qquad\zeta(\alpha)=\sum_{j\ge1}j^{-\alpha}.
\end{equation}
Our main result is the following.

\begin{theorem}\label{main}
Let $N\ge3$ and let $K,H$ satisfy \eqref{condhk}. Then, for any $k\in\mathbb N$ large enough, there exists a solution $u_k$ to \eqref{prob} of the form
$$u_k(x)=\frac1{\lambda_k^\frac{N-2}2}U\left(\frac x{\lambda_k}\right)-\sum_{j=1}^k\frac1{\mu_k^\frac{N-2}2}U\left(\frac{x-\xi_j}{\mu_k}\right)+\phi_k(x),$$
where $U$ is given by \eqref{bubble},
$$\xi_j=\left(e^{\mathrm i\frac{2(j-1)\pi}k},0,\dots,0\right)\in\mathbb C\times\mathbb R^{N-3}\times\{0\}\subset\partial\mathbb R^N_+,$$
$$\lambda_k\underset{k\to+\infty}\to\frac1{\sqrt\kappa},\qquad\qquad\mu_k=\left\{\begin{array}{ll}\frac{\mathfrak a_N+o(1)}{k^2},\quad\mathfrak a_N:=\frac1{2\sqrt\kappa\,\mathfrak c_{(N-2)}^\frac2{N-2}}&\mbox{if }N\ge4,\\\frac{\mathfrak a_3+o(1)}{k^2\log^2k},\quad\mathfrak a_3:=\frac{\pi^2}{2\sqrt\kappa}&\mbox{if }N=3,\end{array}\right.$$
with $\kappa$ as in \eqref{kappa} and $\mathfrak c_{(N-2)}$ as in \eqref{calpha}, and $\|\phi_k\|_*\underset{k\to+\infty}\to0$, where the norm $\|\cdot\|_*$ is defined in \eqref{norm1}.

In particular, $u_k$ changes sign and $\|u_k\|_{L^\infty(\mathbb R^N_+)}\underset{k\to+\infty}\to+\infty$; hence, \eqref{prob} has infinitely many sign-changing solutions.
\end{theorem}

The negative bubbles in Theorem \ref{main} are half-bubbles centered on the boundary, since the points $\xi_j$ lie on $\partial\mathbb R^N_+$. This is the natural choice for general $K,H$: the profile \eqref{bubble} exists for every $(K,H)$ satisfying \eqref{condhk}, whereas a negative bubble concentrating in the interior of $\mathbb R^N_+$ would be a solution to the Yamabe equation in $\mathbb R^N$, which exists only for $K>0$. The leading term of the reduced energy (see Proposition \ref{expansion}) depends on $K$ and $H$ only through the quantity $\kappa$ defined in \eqref{kappa}, which is positive under \eqref{condhk}. This explains why the construction works in the whole range \eqref{condhk}, including the cases $K\le0$ and $H<0$, and why the limits of the parameters $\lambda_k$ and $\mu_k$ depend only on $\kappa$. As in \cite{dmpp11}, the case $N=3$ is special: the interaction of each negative bubble with all the other ones is of order $\mu k\log k$, which produces the logarithmic correction in $\mu_k$, and the sum of the negative bubbles is of order one in a neighborhood of the circle $\{|x'|=1,\,x''=0\}$. Nevertheless, the functional setting of Sections \ref{sec2}--\ref{secred} allows us to treat all the dimensions $N\ge3$ at once (see Remark \ref{remtau}).

The result which is closest to ours is the one of Clapp, Pellacci and Pistoia \cite{cpp26}, and we now compare the two in some detail. Up to a dilation, the problem studied in \cite{cpp26} is \eqref{prob} with $K>0$, the parameter $b$ there corresponding to a positive multiple of $H$ (more precisely, $b=\frac{N-2}2H$ when $K=4N(N-1)$). First of all, Theorem \ref{main} holds for all the values of $(K,H)$ for which positive solutions exist, that is, under \eqref{condhk}, which is also necessary for the existence of positive finite-energy solutions. In particular, when $K>0$ it provides infinitely many sign-changing solutions for every $H<0$, thus answering the question left open in \cite{cpp26}, where at least $m$ solutions are obtained for $H<0$ under the restriction $H\ge-\beta_m\sqrt K$. It also covers the cases $K=0$ and $K<0$, that is, the models of the boundary Yamabe problem with zero or negative scalar curvature, in which the conformal metrics $U_{s,z}^\frac4{N-2}|\mathrm dx|^2$ correspond to flat balls and to geodesic balls of the hyperbolic space; to the best of our knowledge, Theorem \ref{main} is the first existence result of sign-changing solutions for $K<0$. Second, the approach of \cite{cpp26} requires groups of isometries of $\partial\mathbb R^N_+$ with infinite orbits which admit a surjective homomorphism onto $\mathbb Z_2$, and such groups exist only for $N=5$ and $N\ge7$, whereas our construction works in every dimension $N\ge3$, with the same functional setting for all $N$. Third, the solutions in \cite{cpp26} are least-energy solutions in suitable classes of equivariant functions, obtained through a concentration-compactness argument, and no information on their profile is available. On the contrary, our solutions are described explicitly: they consist of a positive bubble surrounded by $k$ negative half-bubbles placed at the vertices of a regular polygon of $\partial\mathbb R^N_+$, their concentration parameters $\lambda_k$ and $\mu_k$ are determined exactly, their energy is $(k+1)\mathfrak E+O\left(\frac k{S_k}\right)$ (see Proposition \ref{expansion}), and $\|u_k\|_{L^\infty(\mathbb R^N_+)}\to+\infty$. Moreover, they are different from the solutions of \cite{cpp26}: the latter are invariant under the diagonal action of $\mathbb S^1$ on $\mathbb C^2\simeq\mathbb R^4\subset\partial\mathbb R^N_+$, whereas $u_k$ is not, since its negative peaks are isolated points of the circle $\{|x'|=1,\,x''=0\}$.

Finally, the two methods are different. The construction of \cite{dmpp11,dmpp13} exploits the invariance of the Yamabe equation in $\mathbb R^N$ under the Kelvin transform, which fixes the scale of the central bubble and removes the corresponding element of the approximate kernel, and it is pointed out in \cite{cpp26} that this invariance is not available for \eqref{prob}. Actually, since $K$ and $H$ are constant, problem \eqref{prob} is invariant under the inversions centered at the points of $\partial\mathbb R^N_+$, which map $\mathbb R^N_+$ onto itself; however, we do not use this invariance. Instead, we keep the scale $\lambda$ of the central bubble as a free parameter, together with the radius $\rho$ of the polygon and the concentration parameter $\widetilde\mu$ of the negative bubbles, and we deal with the resulting non-isolated critical points of the reduced energy by means of the invariance of the problem under dilations (Lemma \ref{scaling}). A similar approach was developed by Guo, Kim, Pistoia and Yan \cite{gkpy} for the critical Hamiltonian system
$$-\Delta u=|v|^{p-1}v,\qquad-\Delta v=|u|^{q-1}u\qquad\mbox{in }\mathbb R^N,\qquad\qquad\frac1{p+1}+\frac1{q+1}=\frac{N-2}N,$$
which is not invariant under the Kelvin transform unless $p=1$ or $p=\frac{N+2}{N-2}$: in \cite{gkpy} the scale of the central bubble is kept as a free parameter as well, and the invariance under dilations is used to deal with the non-isolated critical points of the reduced energy. In our setting, the main additional difficulties come from the boundary nonlinearity and from the profile of the half-bubbles, while the non-degeneracy of the bubble for every $(K,H)$, established in \cite[Lemma 2.1]{a11}, \cite[Theorem 2.1]{cpv} and \cite[Lemma 2.1]{aw25}, replaces the classification of the kernel in $\mathbb R^N$.

The proof of Theorem \ref{main} relies on a Lyapunov--Schmidt reduction in weighted $L^\infty$ spaces, in the spirit of \cite{dmpp11,wy10}. With respect to the case of $\mathbb R^N$, the boundary nonlinearity produces boundary terms in all the estimates, and the profile $U$ is not radially symmetric around its concentration point, which affects both the linear theory and the expansion of the energy. The weighted norms are the same in all dimensions. Since the weight of the correction $\phi$ is of order $k\mu^\frac14\to+\infty$ at the scale of $U_0$, the coefficient of the projection onto the approximate kernel at that scale has to be renormalized accordingly (see Proposition \ref{lin}).

The paper is organized as follows. In Section \ref{sec2} we introduce the ansatz and we estimate the error. In Section \ref{seclin} we develop the linear theory and we solve the nonlinear projected problem. In Section \ref{secred} we study the reduced problem and we prove Theorem \ref{main}. Some technical estimates are collected in the Appendix.

\section{The ansatz and the error}\label{sec2}

For $k\in\mathbb N$ and parameters $\lambda,\rho,\widetilde\mu>0$ we consider
\begin{eqnarray}
\label{ansatz}\Upsilon(x)&:=&U_0(x)-\sum_{j=1}^kU_j(x),\\
\nonumber U_0(x)&:=&\frac1{\lambda^\frac{N-2}2}U\left(\frac x\lambda\right)=\left(\frac{2\sqrt{N(N-1)}\,\lambda}{K\lambda^2+|x-\lambda x_0|^2}\right)^\frac{N-2}2,\\
\nonumber U_j(x)&:=&\frac1{\mu^\frac{N-2}2}U\left(\frac{x-\rho\xi_j}\mu\right)=\left(\frac{2\sqrt{N(N-1)}\,\mu}{K\mu^2+|x-\rho\xi_j-\mu x_0|^2}\right)^\frac{N-2}2,\qquad j=1,\dots,k,
\end{eqnarray}
where
\begin{equation}\label{mutilde}
\mu=\frac{\widetilde\mu}{S_k^\frac2{N-2}},\qquad S_k:=\sum_{j=2}^k\frac1{|\xi_1-\xi_j|^{N-2}}=\left\{\begin{array}{ll}\left(\mathfrak c_{(N-2)}+o(1)\right)k^{N-2}&\mbox{if }N\ge4,\\\frac{1+o(1)}\pi k\log k&\mbox{if }N=3,\end{array}\right.
\end{equation}
by Lemma \ref{sum}, and
$$0<\frac1C<\lambda,\rho,\widetilde\mu<C<+\infty.$$
Thus,
$$\mu=\frac{(1+o(1))\widetilde\mu}{\mathfrak c_{(N-2)}^{2/(N-2)}k^2}\quad\mbox{if }N\ge4,\qquad\qquad\mu=\frac{\pi^2(1+o(1))\widetilde\mu}{k^2\log^2k}\quad\mbox{if }N=3.$$
In particular, in every dimension,
\begin{equation}\label{kmu}
k\sqrt\mu\le C,\qquad\sum_{j=2}^k\frac{\mu^\frac{N-2}2}{|\xi_1-\xi_j|^{N-2}}=\widetilde\mu^\frac{N-2}2\le C,\qquad\log\frac1\mu\le C\log k,
\end{equation}
while
\begin{equation}\label{kmuN}
k\sqrt\mu\ge\frac1C\quad\mbox{if }N\ge4,\qquad\qquad k\sqrt\mu=\widetilde\mu^\frac12\frac k{S_k}=\frac{\pi\widetilde\mu^\frac12+o(1)}{\log k}\underset{k\to+\infty}\to0\quad\mbox{if }N=3.
\end{equation}
Moreover,
$$k\mu^\frac14\asymp k^\frac12\quad\mbox{if }N\ge4,\qquad\qquad k\mu^\frac14\asymp\frac{k^\frac12}{\log^\frac12k}\quad\mbox{if }N=3,$$
so that, in all dimensions,
\begin{equation}\label{kmuquarter}
k\mu^\frac14\underset{k\to+\infty}\to+\infty.
\end{equation}
We denote by $\Gamma:=\{x\in\partial\mathbb R^N_+:\,|x'|=\rho,\,x''=0\}$ the circle containing the points $\rho\xi_j$, we set $\delta(x):=\mathrm{dist}(x,\Gamma)$ and
$$D:=\overline{\mathbb R^N_+}\setminus\bigcup_{j=1}^kB_{\sqrt\mu}(\rho\xi_j).$$

We will use the weights
\begin{eqnarray*}
w_*(x)&:=&\sum_{j=1}^k\frac{\mu^\frac14}{(\mu+|x-\rho\xi_j|)^\frac{2N-3}4},\qquad w_{\mathrm{in}}(x):=\sum_{j=1}^k\frac{\mu^\frac14}{(\mu+|x-\rho\xi_j|)^\frac{2N+5}4},\\
w_\partial(x)&:=&\sum_{j=1}^k\frac{\mu^\frac14}{(\mu+|x-\rho\xi_j|)^\frac{2N+1}4},
\end{eqnarray*}
and the norms
\begin{equation}\label{norm2}
\|(g,h)\|_{**}:=\|g\|_{\mathrm{in}}+\|h\|_\partial,\qquad\|g\|_{\mathrm{in}}:=\sup_{x\in\mathbb R^N_+}\frac{|g(x)|}{w_{\mathrm{in}}(x)},\qquad\|h\|_\partial:=\sup_{x\in\partial\mathbb R^N_+}\frac{|h(x)|}{w_\partial(x)},
\end{equation}
\begin{equation}\label{norm1}
\|\phi\|_*:=\sup_{x\in\mathbb R^N_+}\frac{|\phi(x)|}{w_*(x)}.
\end{equation}
The same weights are used in every dimension $N\ge3$; other possible choices are discussed in Remark \ref{remtau}. Writing $x=(x',x'')\in\mathbb C\times\mathbb R^{N-2}$, we also set
\begin{eqnarray*}
\Omega_j&:=&\left\{x\in\mathbb R^N_+:\,\left\langle\frac{x'}{|x'|},e^{\mathrm i\frac{2(j-1)\pi}k}\right\rangle\ge\cos\frac\pi k\right\}=\left\{x\in\mathbb R^N_+:\,|x-\rho\xi_j|=\min_{i=1,\dots,k}|x-\rho\xi_i|\right\},\\
\Sigma_j&:=&\overline{\Omega_j}\cap\partial\mathbb R^N_+,
\end{eqnarray*}
and, for $x\in\Omega_j$, we write $r_j=r_j(x):=|x-\rho\xi_j|$. Since $\rho\xi_j$ is the closest point to $x\in\Omega_j$ among the points $\rho\xi_i$, for $x\in\Omega_j$ and $i\ne j$ we have
$$2|x-\rho\xi_i|\ge|x-\rho\xi_i|+|x-\rho\xi_j|\ge\rho|\xi_i-\xi_j|;$$
moreover,
$$\left(\bigcup_{i=1}^kB_{\sqrt\mu}(\rho\xi_i)\right)\cap\Omega_j=B_{\sqrt\mu}(\rho\xi_j)\cap\Omega_j.$$
When $N\ge4$, $\sqrt\mu$ is of the same order as the distance between consecutive points $\rho\xi_j$, so that the balls $B_{\sqrt\mu}(\rho\xi_j)$ may overlap. Therefore, all the estimates stated in a ball $B_{\sqrt\mu}(\rho\xi_j)$ are meant to hold in $B_{\sqrt\mu}(\rho\xi_j)\cap\Omega_j$, and the integrals over $\bigcup_{j=1}^kB_{\sqrt\mu}(\rho\xi_j)$ are split accordingly.

The following lemma describes the weights. Its main point is that, by \eqref{kmuquarter}, $w_*$ is of order $k\mu^\frac14\to+\infty$ at the scale of $U_0$; when $N\ge4$, it is even larger in a neighborhood of $\Gamma$.

\begin{lemma}\label{weights}
There exists $C>0$ such that, for any $j=1,\dots,k$ and $x\in\Omega_j$,
\begin{equation}\label{wstar}
\begin{gathered}
\frac1C\left(\frac{\mu^\frac14}{(\mu+r_j)^\frac{2N-3}4}+\frac{k\mu^\frac14}{(1+|x|)^\frac{2N-3}4}+\frac{k\mu^\frac14\chi_{B_{2\rho}(0)}(x)}{(\delta(x)+\sqrt\mu)^\frac{2N-7}4}\right)\le w_*(x)\\
\le C\left(\frac{\mu^\frac14}{(\mu+r_j)^\frac{2N-3}4}+\frac{k\mu^\frac14}{(1+|x|)^\frac{2N-3}4}+\frac{k\mu^\frac14\chi_{B_{2\rho}(0)}(x)}{(\delta(x)+\sqrt\mu)^\frac{2N-7}4}\right),
\end{gathered}
\end{equation}
\begin{equation}\label{wball}
\begin{gathered}
w_*(x)\le C\left(\frac{\mu^\frac14}{(\mu+r_j)^\frac{2N-3}4}+k\mu^\frac14\right)\qquad\mbox{if }r_j\le\sqrt\mu,\\
w_*(x)\le Ck\mu^\frac14\left(\frac1{(1+|x|)^\frac{2N-3}4}+\frac{\chi_{B_{2\rho}(0)}(x)}{(\delta(x)+\sqrt\mu)^\frac{2N-7}4}\right)\qquad\mbox{if }x\in D,
\end{gathered}
\end{equation}
where the term $k\mu^\frac14$ in the first estimate can be omitted if $N\ge4$;
\begin{equation}\label{winwd}
w_{\mathrm{in}}(x)\ge\frac1C\left(\frac{\mu^\frac14}{(\mu+r_j)^\frac{2N+5}4}+\frac{k\mu^\frac14}{(1+|x|)^\frac{2N+5}4}\right),\qquad w_\partial(x)\ge\frac1C\left(\frac{\mu^\frac14}{(\mu+r_j)^\frac{2N+1}4}+\frac{k\mu^\frac14}{(1+|x|)^\frac{2N+1}4}\right),
\end{equation}
and, if $N\ge4$ and $|x|<2\rho$,
\begin{equation}\label{winwdtube}
w_{\mathrm{in}}(x)\ge\frac{k\mu^\frac14}{C(\delta(x)+\sqrt\mu)^\frac{2N+1}4},\qquad w_\partial(x)\ge\frac{k\mu^\frac14}{C(\delta(x)+\sqrt\mu)^\frac{2N-3}4}.
\end{equation}
Moreover,
\begin{equation}\label{sumu}
\sum_{i\ne j}U_i(x)\le\frac C{(1+|x|)^{N-2}},\qquad U_j(x)\le\frac C{(1+|x|)^{N-2}}\quad\mbox{if }r_j\ge\sqrt\mu,
\end{equation}
so that $|\Upsilon|\le C(U_j+1)$ in $B_{\sqrt\mu}(\rho\xi_j)$ and $|\Upsilon(x)|\le C(1+|x|)^{2-N}$ in $D$. Finally, if $N=3$ and $|x|<2\rho$,
\begin{equation}\label{sumu3}
\sum_{i=1}^kU_i(x)\le C\frac{\mu^\frac12}{\mu+r_j}+Ck\mu^\frac12\left(1+\log\frac1{\delta(x)+\frac1k}\right).
\end{equation}
\end{lemma}

When $N=3$, the exponent $\frac{2N-7}4=-\frac14$ is negative, so that the last term in \eqref{wstar} is bounded by a multiple of the second one. In this case, \eqref{wstar} simply says that $w_*$ is comparable to
$$\frac{\mu^\frac14}{(\mu+r_j)^\frac34}+\frac{k\mu^\frac14}{(1+|x|)^\frac34}.$$

\begin{proof}
For $x\in\Omega_j$ and $i\ne j$ we have
$$\mu+|x-\rho\xi_i|\ge\frac\rho2|\xi_i-\xi_j|,\qquad\qquad\mu+|x-\rho\xi_i|\le C(1+|x|).$$
The latter inequality, applied to each of the $k$ terms of the sums, gives the lower bounds by the second terms in \eqref{wstar} and \eqref{winwd}, while the lower bounds by the first terms are obvious.\\ Let $N\ge4$. By \eqref{kmu} and \eqref{kmuN}, Lemma \ref{comparbubble} can be applied with $\theta=\frac14$ and with $\alpha$ equal to $\frac{2N-3}4$, $\frac{2N+5}4$ or $\frac{2N+1}4$; note that $\alpha>1$ and $\theta\le\frac\alpha2$. The lower bound by the last term in \eqref{wstar}, as well as \eqref{winwdtube}, follows from \eqref{comparlow}. The upper bound in \eqref{wstar} follows from \eqref{comparin} in $B_{\sqrt\mu}(\rho\xi_j)\cap\Omega_j$ and from \eqref{comparout} in $D$, and the latter also gives the second estimate in \eqref{wball}. In $B_{\sqrt\mu}(\rho\xi_j)\cap\Omega_j$ the first term in \eqref{wstar} is at least $\frac1C\mu^{\frac14-\frac{2N-3}8}$, while
$$k\mu^\frac14\le Ck\sqrt\mu\,\mu^{\frac14-\frac{2N-3}8},\qquad\qquad\frac{k\mu^\frac14}{(\delta+\sqrt\mu)^\frac{2N-7}4}\le k\sqrt\mu\,\mu^{\frac14-\frac{2N-3}8},$$
with $k\sqrt\mu\le C$; this gives the first estimate in \eqref{wball}, even without the term $k\mu^\frac14$. Finally, \eqref{sumu} follows from \eqref{sD} and from
$$\sum_{i\ne j}U_i(x)\le C\mu^\frac{N-2}2\sum_{i\ne j}\frac1{|\xi_i-\xi_j|^{N-2}}\le C\qquad\mbox{for }x\in\Omega_j\cap B_{2\rho}(0),$$
which holds by \eqref{kmu}.

Let $N=3$. As observed above, the last term in \eqref{wstar} is bounded by a multiple of the second one, so it suffices to prove the upper bound in \eqref{wstar} with the first two terms only. If $|x|\ge2\rho$, then $|x-\rho\xi_i|\ge\frac{|x|}2$ for all $i$, hence $w_*(x)\le Ck\mu^\frac14|x|^{-\frac34}$. If $|x|<2\rho$, Lemma \ref{sum} (with $\alpha=\frac34<1$) gives
$$\sum_{i\ne j}\frac{\mu^\frac14}{|x-\rho\xi_i|^\frac34}\le C\mu^\frac14\sum_{i\ne j}\frac1{|\xi_i-\xi_j|^\frac34}\le Ck\mu^\frac14.$$
The first estimate in \eqref{wball} follows. As for the second one, if $x\in D$ and $|x|<2\rho$, the first term in \eqref{wstar} is at most $\mu^{-\frac18}\le k\mu^\frac14$, because $k\mu^\frac38=k\mu^\frac12\mu^{-\frac18}\to+\infty$ by \eqref{mutilde} and \eqref{kmuN}; if $|x|\ge2\rho$, it is at most $C\mu^\frac14(1+|x|)^{-\frac34}$. Next, we have $U_i(x)\le C\frac{\mu^\frac12}{\mu+|x-\rho\xi_i|}$. If $|x|<2\rho$, then
$$\sum_{i\ne j}U_i(x)\le C\mu^\frac12\sum_{i\ne j}\frac1{|\xi_i-\xi_j|}=C\mu^\frac12S_k\le C,$$
while if $|x|\ge2\rho$, then $\sum_iU_i(x)\le Ck\mu^\frac12|x|^{-1}\le C|x|^{-1}$; this proves \eqref{sumu}. To prove \eqref{sumu3}, let $\hat x\in\Gamma$ be a point at distance $\delta(x)$ from $x$. Then
$$|x-\rho\xi_i|\ge\frac14\left(\delta(x)+|\hat x-\rho\xi_i|\right),$$
and the $m$-th closest point to $\hat x$ among the points $\rho\xi_i$, $i\ne j$, satisfies $|\hat x-\rho\xi_i|\ge\frac{cm}k$, so that
$$\sum_{i\ne j}\frac{\mu^\frac12}{|x-\rho\xi_i|}\le C\mu^\frac12\sum_{m=1}^k\frac1{\delta(x)+\frac{cm}k}\le Ck\mu^\frac12\left(1+\log\frac1{\delta(x)+\frac1k}\right).$$
\end{proof}

We set $c_K:=\frac{N-2}{4(N-1)}K$ and $c_H:=\frac{N-2}2H$. The error is
\begin{equation}\label{error}
\mathcal E=\left(\begin{array}{c}\mathcal E_{\mathrm{in}}\\\mathcal E_\partial\end{array}\right):=\left(\begin{array}{c}\Delta\Upsilon+c_K|\Upsilon|^\frac4{N-2}\Upsilon\\\partial_{x_N}\Upsilon+c_H|\Upsilon|^\frac2{N-2}\Upsilon\end{array}\right)=\left(\begin{array}{c}c_K\left(|\Upsilon|^\frac4{N-2}\Upsilon-U_0^\frac{N+2}{N-2}+\sum_{j=1}^kU_j^\frac{N+2}{N-2}\right)\\c_H\left(|\Upsilon|^\frac2{N-2}\Upsilon-U_0^\frac N{N-2}+\sum_{j=1}^kU_j^\frac N{N-2}\right)\end{array}\right),
\end{equation}
where we used the fact that each $U_j$, $j=0,\dots,k$, solves \eqref{prob}.

\begin{proposition}\label{errnorm}
There exists $C>0$ such that
$$\|\mathcal E\|_{**}\le C\mu^{\min\left\{\frac{2N-5}4,\frac{2N-1}8\right\}},$$
that is,
$$\|\mathcal E\|_{**}\le C\mu^\frac14\quad\mbox{if }N=3,\qquad\|\mathcal E\|_{**}\le C\mu^\frac34\quad\mbox{if }N=4,\qquad\|\mathcal E\|_{**}\le C\mu^\frac{2N-1}8\quad\mbox{if }N\ge5.$$
More precisely, for $x\in\Omega_j$,
\begin{equation}\label{errpoint}
\begin{gathered}
|\mathcal E_{\mathrm{in}}(x)|\le\left\{\begin{array}{ll}C\frac{\mu^2}{(\mu+r_j)^4}&\mbox{if }r_j\le\sqrt\mu,\\\frac C{(1+|x|)^4}\sum_{i=1}^kU_i(x)&\mbox{if }r_j\ge\sqrt\mu,\end{array}\right.\\
|\mathcal E_\partial(x)|\le\left\{\begin{array}{ll}C\frac\mu{(\mu+r_j)^2}&\mbox{if }r_j\le\sqrt\mu,\\\frac C{(1+|x|)^2}\sum_{i=1}^kU_i(x)&\mbox{if }r_j\ge\sqrt\mu.\end{array}\right.
\end{gathered}
\end{equation}
If $H=0$, then $\mathcal E_\partial=0$ and
$$\|\mathcal E\|_{**}\le C\mu^{\min\left\{\frac{2N-5}4,\frac{2N+3}8\right\}}.$$
\end{proposition}

\begin{proof}
By symmetry, it suffices to estimate $\mathcal E$ in $\Omega_1$; we write $r:=r_1$. By Lemma \ref{equivnorm} and scaling,
\begin{equation}\label{ujsize}
\begin{gathered}
\frac1C\frac{\mu^\frac{N-2}2}{(\mu+|x-\rho\xi_j|)^{N-2}}\le U_j(x)\le C\frac{\mu^\frac{N-2}2}{(\mu+|x-\rho\xi_j|)^{N-2}},\\
\frac1C\frac1{(1+|x|)^{N-2}}\le U_0(x)\le\frac C{(1+|x|)^{N-2}}.
\end{gathered}
\end{equation}
We consider two regions.\\\\
{\bf\emph{The region $r\le\sqrt\mu$.} }Here $\Upsilon=-U_1+V$, with $V:=U_0-\sum_{j\ge2}U_j$ and $|V|\le C$ by \eqref{ujsize} and \eqref{sumu}. By the elementary inequality
$$\left||a+b|^\frac4{N-2}(a+b)-|a|^\frac4{N-2}a\right|\le C\left(|a|^\frac4{N-2}|b|+|b|^\frac{N+2}{N-2}\right),$$
we get
$$|\mathcal E_{\mathrm{in}}|\le C\left(U_1^\frac4{N-2}|V|+|V|^\frac{N+2}{N-2}+U_0^\frac{N+2}{N-2}+\sum_{j\ge2}U_j^\frac{N+2}{N-2}\right)\le C\left(U_1^\frac4{N-2}+1\right)\le C\frac{\mu^2}{(\mu+r)^4},$$
since $\frac{\mu^2}{(\mu+r)^4}\ge\frac1{16}$ for $r\le\sqrt\mu$. Therefore, by \eqref{winwd},
$$\frac{|\mathcal E_{\mathrm{in}}(x)|}{w_{\mathrm{in}}(x)}\le C\mu^\frac74(\mu+r)^\frac{2N-11}4\le C\mu^{\min\left\{\frac{N-2}2,\frac{2N+3}8\right\}},$$
where the maximum over $r\in[0,\sqrt\mu]$ is attained at $r=0$ or at $r=\sqrt\mu$. In the same way, for $x\in\Sigma_1$ with $r\le\sqrt\mu$,
$$|\mathcal E_\partial|\le C\left(U_1^\frac2{N-2}+1\right)\le C\frac\mu{(\mu+r)^2},\qquad\frac{|\mathcal E_\partial(x)|}{w_\partial(x)}\le C\mu^\frac34(\mu+r)^\frac{2N-7}4\le C\mu^{\min\left\{\frac{N-2}2,\frac{2N-1}8\right\}}.$$
{\bf \emph{The region $r\ge\sqrt\mu$.} } Here $\sum_{i=1}^kU_i\le C(1+|x|)^{2-N}$ by \eqref{sumu}, while $U_0\ge\frac1C(1+|x|)^{2-N}$. Expanding around $U_0$ we get
$$|\mathcal E_{\mathrm{in}}|\le C\left(U_0^\frac4{N-2}\sum_{i=1}^kU_i+\Big(\sum_{i=1}^kU_i\Big)^\frac{N+2}{N-2}+\sum_{i=1}^kU_i^\frac{N+2}{N-2}\right)\le\frac C{(1+|x|)^4}\sum_{i=1}^kU_i$$
and, similarly,
$$|\mathcal E_\partial|\le\frac C{(1+|x|)^2}\sum_{i=1}^kU_i\qquad\mbox{on }\partial\mathbb R^N_+.$$
This proves \eqref{errpoint}. Comparing the $i$-th term of $\sum_iU_i$, estimated by \eqref{ujsize}, with the $i$-th term of $w_{\mathrm{in}}$, and using $\sqrt\mu\le\mu+r_i\le C(1+|x|)$, we get
$$\frac{|\mathcal E_{\mathrm{in}}(x)|}{w_{\mathrm{in}}(x)}\le C\sup_{s\ge\sqrt\mu}\frac{\mu^\frac{2N-5}4s^\frac{13-2N}4}{(1+s)^4}\le C\mu^{\min\left\{\frac{2N-5}4,\frac{2N+3}8\right\}},$$
$$\frac{|\mathcal E_\partial(x)|}{w_\partial(x)}\le C\sup_{s\ge\sqrt\mu}\frac{\mu^\frac{2N-5}4s^\frac{9-2N}4}{(1+s)^2}\le C\mu^{\min\left\{\frac{2N-5}4,\frac{2N-1}8\right\}}.$$
Putting everything together, and noting that $\frac{N-2}2>\frac{2N-5}4$ and $\frac{2N+3}8>\frac{2N-1}8$, we obtain the claim.
\end{proof}

\section{Linear theory}\label{seclin}

We define
\begin{equation}\label{lhat}
\widehat{\mathcal L}\phi:=\left(\begin{array}{c}\Delta\phi+\frac{N+2}{4(N-1)}KU^\frac4{N-2}\phi\\\partial_{x_N}\phi+\frac N2HU^\frac2{N-2}\phi\end{array}\right)
\end{equation}
and
\begin{eqnarray*}
Z_i(x)&:=&\frac{x_i}{\left(K+|x-x_0|^2\right)^\frac N2}\qquad i=1,\dots,N-1,\\
Z_N(x)&:=&\frac{K+N(N-1)H^2-|x|^2}{\left(K+|x-x_0|^2\right)^\frac N2}.
\end{eqnarray*}
Up to multiplicative constants (and up to the sign),
$$Z_i=\partial_{x_i}U\quad\mbox{for }i\le N-1,\qquad\qquad Z_N=\frac{N-2}2U+x\cdot\nabla U,$$
hence $\widehat{\mathcal L}Z_i=0$ for all $i$. For $j=0,\dots,k$ we consider the operator
\begin{equation}\label{lj}
\mathcal L_j\phi:=\left(\begin{array}{c}\Delta\phi+\frac{N+2}{4(N-1)}KU_j^\frac4{N-2}\phi\\\partial_{x_N}\phi+\frac N2HU_j^\frac2{N-2}\phi\end{array}\right),
\end{equation}
and we set
\begin{eqnarray*}
\widetilde Z_\lambda(x)&:=&\partial_\lambda U_0(x)=-\frac{N-2}2\left(2\sqrt{N(N-1)}\right)^\frac{N-2}2\frac1{\lambda^\frac N2}Z_N\left(\frac x\lambda\right),\\
\widetilde Z_{j,\rho}(x)&:=&\partial_\rho U_j(x)=(N-2)\left(2\sqrt{N(N-1)}\right)^\frac{N-2}2\frac1{\mu^\frac N2}\left(\Re(\xi_j)Z_1\left(\frac{x-\rho\xi_j}\mu\right)\right.\\*
&&\left.+\Im(\xi_j)Z_2\left(\frac{x-\rho\xi_j}\mu\right)\right),\\
\widetilde Z_{j,\mu}(x)&:=&\partial_\mu U_j(x)=-\frac{N-2}2\left(2\sqrt{N(N-1)}\right)^\frac{N-2}2\frac1{\mu^\frac N2}Z_N\left(\frac{x-\rho\xi_j}\mu\right),
\end{eqnarray*}
so that $\mathcal L_0\widetilde Z_\lambda=0$ and $\mathcal L_j\widetilde Z_{j,l}=0$ for $l\in\{\rho,\mu\}$. Here we used the identity $|x_0|^2=N(N-1)H^2$, which gives
$$\partial_\lambda\left(\lambda^{-\frac{N-2}2}U\left(\frac x\lambda\right)\right)_{|\lambda=1}=-\frac{N-2}2\left(2\sqrt{N(N-1)}\right)^\frac{N-2}2Z_N,$$
$$\partial_{x_i}U=-(N-2)\left(2\sqrt{N(N-1)}\right)^\frac{N-2}2Z_i\qquad\mbox{for }i\le N-1.$$

We look for a solution to \eqref{prob} of the form $u=\Upsilon+\phi$, which amounts to
$$\mathcal E+\mathcal L\phi+\mathcal N(\phi)=0,$$
where
$$\mathcal L\phi:=\left(\begin{array}{c}\Delta\phi+\frac{N+2}{4(N-1)}K|\Upsilon|^\frac4{N-2}\phi\\\partial_{x_N}\phi+\frac N2H|\Upsilon|^\frac2{N-2}\phi\end{array}\right),$$
$$\mathcal N(\phi):=\left(\begin{array}{c}\frac{N-2}{4(N-1)}K\left(|\Upsilon+\phi|^\frac4{N-2}(\Upsilon+\phi)-|\Upsilon|^\frac4{N-2}\Upsilon-\frac{N+2}{N-2}|\Upsilon|^\frac4{N-2}\phi\right)\\\frac{N-2}2H\left(|\Upsilon+\phi|^\frac2{N-2}(\Upsilon+\phi)-|\Upsilon|^\frac2{N-2}\Upsilon-\frac N{N-2}|\Upsilon|^\frac2{N-2}\phi\right)\end{array}\right).$$

We impose the symmetries
\begin{eqnarray}
\label{phisym}\phi(x',x'')&=&\phi\left(e^{\mathrm i\frac{2\pi}k}x',x''\right)\qquad\mbox{a.e. }x\in\mathbb R^N_+,\\
\label{phisym2}\phi(x_1,\dots,x_i,\dots,x_N)&=&\phi(x_1,\dots,-x_i,\dots,x_N),\qquad\mbox{a.e. }x\in\mathbb R^N_+,\,i=2,\dots,N-1,
\end{eqnarray}
and the analogous ones for $g$ in $\mathbb R^N_+$ and for $h$ on $\partial\mathbb R^N_+$:
\begin{eqnarray}
\label{gsym}&&g\mbox{ satisfies \eqref{phisym} and \eqref{phisym2} a.e. in }\mathbb R^N_+,\\
\label{hsym}&&h\mbox{ satisfies \eqref{phisym} and \eqref{phisym2} (with }i=2,\dots,N-1)\mbox{ a.e. on }\partial\mathbb R^N_+.
\end{eqnarray}
Note that $\Upsilon$, hence $\mathcal E$, has all these symmetries, since the set $\{\xi_j\}$ is invariant under the rotation of angle $\frac{2\pi}k$ in the $(x_1,x_2)$-plane and under the reflections $x_i\mapsto-x_i$, $i=2,\dots,N-1$.

We define
\begin{equation}\label{x}
\mathbf X:=\left\{(g,h)\in L^\infty\left(\mathbb R^N_+\right)\times L^\infty\left(\partial\mathbb R^N_+\right):\|(g,h)\|_{**}<+\infty,\,g,h\mbox{ satisfy }\eqref{gsym},\eqref{hsym}\right\}.
\end{equation}
Note that no orthogonality condition is imposed on $(g,h)\in\mathbf X$: the components of $(g,h)$ along the approximate kernel are absorbed by the constants $\mathfrak c$ in \eqref{linproj} below. Setting
\begin{eqnarray*}
W_\lambda&:=&\left(\begin{array}{c}\frac{N+2}{4(N-1)}KU_0^\frac4{N-2}\widetilde Z_\lambda\\\frac N2HU_0^\frac2{N-2}\widetilde Z_\lambda\end{array}\right),\\
W_l&:=&\sum_{j=1}^k\left(\begin{array}{c}\frac{N+2}{4(N-1)}KU_j^\frac4{N-2}\widetilde Z_{j,l}\\\frac N2HU_j^\frac2{N-2}\widetilde Z_{j,l}\end{array}\right),\qquad l\in\{\rho,\mu\},\\
\langle(g,h),\phi\rangle&:=&\int_{\mathbb R^N_+}g\phi+\int_{\partial\mathbb R^N_+}h\phi,
\end{eqnarray*}
we also define
\begin{equation}\label{y}
\mathbf Y:=\left\{\phi\in\mathcal D^{1,2}\left(\mathbb R^N_+\right):\|\phi\|_*<+\infty,\,\phi\mbox{ satisfies }\eqref{phisym},\eqref{phisym2},\,\langle W_\lambda,\phi\rangle=\langle W_\rho,\phi\rangle=\langle W_\mu,\phi\rangle=0\right\}.
\end{equation}

We point out that all these integrals are finite for fixed $k$. Indeed, since
$$\left|\widetilde Z_\lambda\right|+U_0\le\frac C{(1+|x|)^{N-2}},$$
\eqref{norm1} and \eqref{norm2} give
\begin{eqnarray*}
&&\int_{\mathbb R^N_+}\left|g\widetilde Z_\lambda\right|+\int_{\partial\mathbb R^N_+}\left|h\widetilde Z_\lambda\right|+\int_{\mathbb R^N_+}\left|U_0^\frac4{N-2}\widetilde Z_\lambda\phi\right|+\int_{\partial\mathbb R^N_+}\left|U_0^\frac2{N-2}\widetilde Z_\lambda\phi\right|\\
&\le&C_k\left(\|g\|_{\mathrm{in}}\int_{\mathbb R^N_+}\frac{\mathrm dx}{(1+|x|)^{\frac{2N+5}4+N-2}}+\|h\|_\partial\int_{\partial\mathbb R^N_+}\frac{\mathrm dx}{(1+|x|)^{\frac{2N+1}4+N-2}}\right.\\
&&\left.+\|\phi\|_*\left(\int_{\mathbb R^N_+}\frac{\mathrm dx}{(1+|x|)^{N+2+\frac{2N-3}4}}+\int_{\partial\mathbb R^N_+}\frac{\mathrm dx}{(1+|x|)^{N+\frac{2N-3}4}}\right)\right)\le C_k(\|(g,h)\|_{**}+\|\phi\|_*),
\end{eqnarray*}
and similar estimates hold for the terms involving $\widetilde Z_{j,l}$.

\begin{proposition}\label{lin}
Let $\mathbf X$ and $\mathbf Y$ be defined by \eqref{x} and \eqref{y}. If $k$ is large enough, then for any $(g,h)\in\mathbf X$ there exists a unique $(\phi,\mathfrak c_\lambda,\mathfrak c_\rho,\mathfrak c_\mu)\in\mathbf Y\times\mathbb R^3$ such that
\begin{equation}\label{linproj}
\mathcal L\phi=\left(\begin{array}{c}g\\h\end{array}\right)+\mathfrak c_\lambda W_\lambda+\mathfrak c_\rho W_\rho+\mathfrak c_\mu W_\mu.
\end{equation}
Moreover, there exists $C>0$ such that
$$\|\phi\|_*+\frac{|\mathfrak c_\lambda|}{k\mu^\frac14}+\frac{|\mathfrak c_\rho|+|\mathfrak c_\mu|}\mu\le C\|(g,h)\|_{**}.$$
\end{proposition}

By \eqref{wstar} and \eqref{kmuquarter}, the weight $w_*$ is of order $k\mu^\frac14\to+\infty$ at the scale of $U_0$, that is, on compact subsets of $\overline{\mathbb R^N_+}\setminus\Gamma$. This explains the normalization of $\mathfrak c_\lambda$, which is the coefficient of the approximate kernel at the scale of $U_0$, and the fact that the scale of $U_0$ has to be treated separately in the proof of Proposition \ref{lin} (see Step 2 below).

\begin{lemma}\label{linsol}
Let $\widehat{\mathcal L}$ be defined by \eqref{lhat}.
\begin{itemize}
\item The only solution $\Phi\in C^2\left(\overline{\mathbb R^N_+}\right)$ to $\widehat{\mathcal L}\Phi=0$ with $|\Phi(x)|\le C(1+|x|)^{-\alpha}$ for some $C,\alpha>0$ which satisfies \eqref{phisym}, \eqref{phisym2} and
\begin{equation}\label{ortzn}
\frac{N+2}{4(N-1)}K\int_{\mathbb R^N_+}U^\frac4{N-2}Z_N\Phi+\frac N2H\int_{\partial\mathbb R^N_+}U^\frac2{N-2}Z_N\Phi=0
\end{equation}
is $\Phi\equiv0$.
\item The only solution $\Phi\in C^2\left(\overline{\mathbb R^N_+}\right)$ to $\widehat{\mathcal L}\Phi=0$ with $|\Phi(x)|\le C(1+|x|)^{-\alpha}$ for some $C,\alpha>0$ which satisfies \eqref{phisym2}, \eqref{ortzn} and
\begin{equation}\label{ortz1}
\frac{N+2}{4(N-1)}K\int_{\mathbb R^N_+}U^\frac4{N-2}Z_1\Phi+\frac N2H\int_{\partial\mathbb R^N_+}U^\frac2{N-2}Z_1\Phi=0
\end{equation}
is $\Phi\equiv0$.
\end{itemize}
\end{lemma}

\begin{proof}
By the non-degeneracy of $U$ (see \cite[Lemma 2.1]{a11}, \cite[Theorem 2.1]{cpv} and \cite[Lemma 2.1]{aw25}), $\Phi$ belongs to the linear span of $Z_1,\dots,Z_N$. We first observe that, for $i=1,\dots,N$,
\begin{equation}\label{energyZ}
\frac{N+2}{4(N-1)}K\int_{\mathbb R^N_+}U^\frac4{N-2}Z_i^2+\frac N2H\int_{\partial\mathbb R^N_+}U^\frac2{N-2}Z_i^2=\int_{\mathbb R^N_+}|\nabla Z_i|^2>0,
\end{equation}
as one sees by testing $\widehat{\mathcal L}Z_i=0$ against $Z_i$. This is allowed, since
$$|Z_i(x)|\le\frac C{(1+|x|)^{N-2}},\qquad\qquad|\nabla Z_i(x)|\le\frac C{(1+|x|)^{N-1}},$$
so that $Z_i\in\mathcal D^{1,2}\left(\mathbb R^N_+\right)$. Note that the quantity in \eqref{energyZ} is positive even when $K$ or $H$ is negative.

Since $Z_i$ is odd with respect to $x_i$ for $i=2,\dots,N-1$, while $Z_1$ and $Z_N$ are even with respect to these variables, the solutions satisfying \eqref{phisym2} form the linear span of $Z_1$ and $Z_N$. Imposing \eqref{ortzn} and \eqref{ortz1} we obtain $\Phi=0$, because the matrix of the two orthogonality conditions on $\mathrm{span}\{Z_1,Z_N\}$ is diagonal (since $Z_1$ is odd and $Z_N$, $U$ are even in $x_1$), and its entries are positive by \eqref{energyZ}. This proves the second statement.

Similarly, a function $c_1Z_1+c_NZ_N$ satisfies \eqref{phisym} (with $k\ge3$) only if $c_1=0$, and the only multiple of $Z_N$ which satisfies \eqref{ortzn} is $0$, again by \eqref{energyZ}. This proves the first statement.
\end{proof}

\begin{lemma}\label{c}
Assume that $(\phi,\mathfrak c_\lambda,\mathfrak c_\rho,\mathfrak c_\mu)\in\mathbf Y\times\mathbb R^3$ solves \eqref{linproj} for some $(g,h)\in\mathbf X$. Then there exists $C>0$ such that
$$\frac{|\mathfrak c_\lambda|}{k\mu^\frac14}+\frac{|\mathfrak c_\rho|+|\mathfrak c_\mu|}\mu\le C\left(\|(g,h)\|_{**}+\left(\mu^\frac18+k\mu^\frac{N-2}2\right)\|\phi\|_*\right);$$
note that $\mu^\frac18+k\mu^\frac{N-2}2\to0$ as $k\to+\infty$, by \eqref{kmu} and \eqref{kmuN}.
\end{lemma}

\begin{proof}
Throughout the proof we use the inequality $|\phi|\le\|\phi\|_*w_*$, Lemma \ref{weights}, Lemmas \ref{integral} and \ref{tube} to compute the integrals and, when $N\ge4$, the bounds \eqref{sD}. We write $r_j:=|x-\rho\xi_j|$. The proof consists of two steps.
\\\\
{\bf \emph{Step 1: testing against $\widetilde Z_\lambda$.} } We test \eqref{linproj} against $\widetilde Z_\lambda$ and integrate by parts; since $\mathcal L_0\widetilde Z_\lambda=0$, we get
\begin{eqnarray*}
&&\frac{N+2}{4(N-1)}K\int_{\mathbb R^N_+}\left(|\Upsilon|^\frac4{N-2}-U_0^\frac4{N-2}\right)\widetilde Z_\lambda\phi+\frac N2H\int_{\partial\mathbb R^N_+}\left(|\Upsilon|^\frac2{N-2}-U_0^\frac2{N-2}\right)\widetilde Z_\lambda\phi\\
&=&\int_{\mathbb R^N_+}g\widetilde Z_\lambda+\int_{\partial\mathbb R^N_+}h\widetilde Z_\lambda+\mathfrak c_\lambda\langle W_\lambda,\widetilde Z_\lambda\rangle+\sum_{l\in\{\rho,\mu\}}\mathfrak c_l\langle W_l,\widetilde Z_\lambda\rangle.
\end{eqnarray*}
Recall that $|\widetilde Z_\lambda|+U_0\le C(1+|x|)^{2-N}$ and $U_0\ge\frac1C(1+|x|)^{2-N}$. In $B_{\sqrt\mu}(\rho\xi_j)$ we have, by \eqref{sumu},
$$\left||\Upsilon|^\frac4{N-2}-U_0^\frac4{N-2}\right|\le C\left(U_j^\frac4{N-2}+1\right)\le C\frac{\mu^2}{(\mu+r_j)^4},$$
and $w_*$ is estimated by \eqref{wball}; hence, by \eqref{integral3},
$$\int_{B_{\sqrt\mu}(\rho\xi_j)}\left||\Upsilon|^\frac4{N-2}-U_0^\frac4{N-2}\right||\widetilde Z_\lambda||\phi|\le C\|\phi\|_*\int_{B_{\sqrt\mu}(0)}\frac{\mu^2}{(\mu+|x|)^4}\left(\frac{\mu^\frac14}{(\mu+|x|)^\frac{2N-3}4}+k\mu^\frac14\right)\mathrm dx$$
$$\le C\|\phi\|_*\left(\mu^{\min\left\{\frac{N-2}2,\frac{2N+5}8\right\}}+k\mu^\frac{2N-1}4\log\frac1\mu\right),$$
and the sum over $j$ is bounded by
$$Ck\mu^\frac14\left(\mu^\frac18+k\mu^\frac{N-2}2\right)\|\phi\|_*.$$
In $D$, if $N\ge4$, we have $\sum_{i=1}^kU_i\le C$, and $\sum_{i=1}^kU_i\le CU_0$ if $|x|\ge2\rho$, by \eqref{sD}; hence, by Lemma \ref{abp},
$$\left||\Upsilon|^\frac4{N-2}-U_0^\frac4{N-2}\right|\le C\Big(\sum_{i=1}^kU_i\Big)\max\Big\{U_0,\sum_{i=1}^kU_i\Big\}^\frac{6-N}{N-2}\le C(1+|x|)^{N-6}\sum_{i=1}^kU_i.$$
Therefore, by \eqref{wball}, \eqref{sD} and \eqref{tube1} (with $a=\frac{6N-19}4$),
\begin{eqnarray*}
&&\int_D\left||\Upsilon|^\frac4{N-2}-U_0^\frac4{N-2}\right||\widetilde Z_\lambda||\phi|\\
&\le&Ck\mu^\frac14\|\phi\|_*\left(\int_{B_{2\rho}(0)}\frac{\mu^\frac{N-3}2\,\mathrm dx}{(\delta(x)+\sqrt\mu)^\frac{6N-19}4}+\mu^\frac{N-3}2\int_{\mathbb R^N_+\setminus B_{2\rho}(0)}\frac{\mathrm dx}{(1+|x|)^{N+2+\frac{2N-3}4}}\right)\\
&\le&Ck\mu^\frac14\left(\mu^\frac{N-3}2+\mu^\frac{2N+3}8\right)\|\phi\|_*\le Ck\mu^\frac14\mu^\frac18\|\phi\|_*.
\end{eqnarray*}
If $N=3$, then in $D$ we have, by Lemma \ref{abp}, \eqref{sumu} and \eqref{wball},
$$\left||\Upsilon|^4-U_0^4\right|\le C\Big(\sum_iU_i\Big)\Big(U_0+\sum_iU_i\Big)^3\le\frac C{(1+|x|)^3}\sum_iU_i,$$
$$|\widetilde Z_\lambda|\le\frac C{1+|x|},\qquad\qquad w_*\le\frac{Ck\mu^\frac14}{(1+|x|)^\frac34};$$
since
$$\int_{\mathbb R^3_+}\frac{U_i}{(1+|x|)^\frac{19}4}\le C\mu^\frac12,$$
the integral over $D$ is bounded by $Ck\mu^\frac14\cdot k\mu^\frac12\|\phi\|_*$.

The boundary integral is estimated in the same way. In $B_{\sqrt\mu}(\rho\xi_j)$ we use
$$\left||\Upsilon|^\frac2{N-2}-U_0^\frac2{N-2}\right|\le C\frac\mu{(\mu+r_j)^2}$$
and \eqref{integral4}, which give, after summing over $j$, the bound
$$Ck\left(\mu^{\min\left\{\frac{N-2}2,\frac{2N+1}8\right\}}+k\mu^\frac{2N-1}4\log\frac1\mu\right)\|\phi\|_*.$$
In $D$ we use
$$\left||\Upsilon|^\frac2{N-2}-U_0^\frac2{N-2}\right|\le C(1+|x|)^{N-4}\sum_iU_i$$
and, if $N\ge4$, the second part of \eqref{tube1}, which give the bound $Ck\mu^\frac14\left(\mu^\frac{N-3}2+\mu^\frac{2N-1}8\right)\|\phi\|_*$; if $N=3$, we obtain the bound $Ck\mu^\frac14\cdot k\mu^\frac12\|\phi\|_*$. All in all,
\begin{equation}\label{cin}
\left|\int_{\mathbb R^N_+}\left(|\Upsilon|^\frac4{N-2}-U_0^\frac4{N-2}\right)\widetilde Z_\lambda\phi\right|+\left|\int_{\partial\mathbb R^N_+}\left(|\Upsilon|^\frac2{N-2}-U_0^\frac2{N-2}\right)\widetilde Z_\lambda\phi\right|\le Ck\mu^\frac14\left(\mu^\frac18+k\mu^\frac{N-2}2\right)\|\phi\|_*.
\end{equation}
As for the next term, since $\frac{2N+5}4<N$,
\begin{eqnarray*}
\left|\int_{\mathbb R^N_+}g\widetilde Z_\lambda\right|&\le&C\|g\|_{\mathrm{in}}\int_{\mathbb R^N_+}\left|\widetilde Z_\lambda\right|\sum_{j=1}^k\frac{\mu^\frac14}{(\mu+|x-\rho\xi_j|)^\frac{2N+5}4}\mathrm dx\\
&\le&Ck\|g\|_{\mathrm{in}}\int_{\mathbb R^N_+}\frac1{(1+|x|)^{N-2}}\frac{\mu^\frac14}{(\mu+|x-\rho\xi_1|)^\frac{2N+5}4}\mathrm dx\le Ck\mu^\frac14\|g\|_{\mathrm{in}},
\end{eqnarray*}
and, since $\frac{2N+1}4<N-1$, a similar estimate for the boundary term gives
$$\left|\int_{\partial\mathbb R^N_+}h\widetilde Z_\lambda\right|\le Ck\mu^\frac14\|h\|_\partial.$$
Moreover, by scaling and \eqref{energyZ},
$$\langle W_\lambda,\widetilde Z_\lambda\rangle=\frac{(N-2)^2\left(2\sqrt{N(N-1)}\right)^{N-2}}{4\lambda^2}\left(\frac{N+2}{4(N-1)}K\int_{\mathbb R^N_+}U^\frac4{N-2}Z_N^2+\frac N2H\int_{\partial\mathbb R^N_+}U^\frac2{N-2}Z_N^2\right)$$
$$=\frac{(N-2)^2\left(2\sqrt{N(N-1)}\right)^{N-2}}{4\lambda^2}\int_{\mathbb R^N_+}|\nabla Z_N|^2\ge\frac1C.$$
For $l\in\{\rho,\mu\}$,
\begin{eqnarray*}
\left|\int_{\mathbb R^N_+}\sum_{j=1}^kU_j^\frac4{N-2}\widetilde Z_\lambda\widetilde Z_{j,l}\right|&\le&C\sum_{j=1}^k\int_{\mathbb R^N_+}\frac1{\mu^\frac{N+4}2}U\left(\frac{x-\rho\xi_j}\mu\right)^\frac{N+2}{N-2}\frac1{\lambda^\frac N2}\left|Z_N\left(\frac x\lambda\right)\right|\mathrm dx\\
&\le&C\mu^\frac{N-4}2\sum_{j=1}^k\int_{\mathbb R^N_+}U(y)^\frac{N+2}{N-2}\left|Z_N\left(\frac{\mu y+\rho\xi_j}\lambda\right)\right|\mathrm dy\le Ck\mu^\frac{N-4}2.
\end{eqnarray*}
A similar argument for the boundary term leads to
\begin{equation}\label{clambda}
\frac{|\mathfrak c_\lambda|}{k\mu^\frac14}\le C\left(\|(g,h)\|_{**}+\left(\mu^\frac18+k\mu^\frac{N-2}2\right)\|\phi\|_*+\mu^\frac{2N-5}4\frac{|\mathfrak c_\rho|+|\mathfrak c_\mu|}\mu\right).
\end{equation}
{\bf\emph{Step 2: testing against $\widetilde Z_{1,l}$, $l\in\{\rho,\mu\}$.}} We obtain the corresponding estimates for $\mathfrak c_\rho$ and $\mathfrak c_\mu$ by testing \eqref{linproj} against $\widetilde Z_{1,l}$:
\begin{eqnarray*}
&&\frac{N+2}{4(N-1)}K\int_{\mathbb R^N_+}\left(|\Upsilon|^\frac4{N-2}-U_1^\frac4{N-2}\right)\widetilde Z_{1,l}\phi+\frac N2H\int_{\partial\mathbb R^N_+}\left(|\Upsilon|^\frac2{N-2}-U_1^\frac2{N-2}\right)\widetilde Z_{1,l}\phi\\
&=&\int_{\mathbb R^N_+}g\widetilde Z_{1,l}+\int_{\partial\mathbb R^N_+}h\widetilde Z_{1,l}+\mathfrak c_\lambda\langle W_\lambda,\widetilde Z_{1,l}\rangle+\sum_{m\in\{\rho,\mu\}}\mathfrak c_m\langle W_m,\widetilde Z_{1,l}\rangle.
\end{eqnarray*}
Here
$$|\widetilde Z_{1,l}(x)|\le\frac C\mu\widehat U_1(x),\qquad\qquad\widehat U_1(x):=\frac{\mu^\frac{N-2}2}{(\mu+r_1)^{N-2}}.$$
We split the first integral as before.\\\\
{\bf 1)} In $B_{\sqrt\mu}(\rho\xi_1)$ we have $\Upsilon=-U_1+V$ with $|V|\le C$ and $U_1\ge\frac1C$, so that, by Lemma \ref{abp},
$$\left||\Upsilon|^\frac4{N-2}-U_1^\frac4{N-2}\right|\le C\left(U_1^\frac{6-N}{N-2}+1\right),\qquad U_1^\frac{6-N}{N-2}\widehat U_1\le C\frac{\mu^2}{(\mu+r_1)^4}.$$
Using \eqref{wball} and \eqref{integral3} as in Step 1, we see that the integral over $B_{\sqrt\mu}(\rho\xi_1)$ is bounded by
$$\frac C\mu\left(\mu^{\min\left\{\frac{N-2}2,\frac{2N+5}8\right\}}+k\mu^\frac{2N-1}4\log\frac1\mu+\mu^{\min\left\{2,\frac{2N+5}8\right\}}+{k\mu^\frac{2N+1}4}\right)\|\phi\|_*\le\frac C\mu\left(\mu^\frac18+k\mu^\frac{N-2}2\right)\|\phi\|_*,$$
where the last two terms in the brackets come from $\int_{B_{\sqrt\mu}(\rho\xi_1)}\widehat U_1w_*$.\\
{\bf 2)} In $B_{\sqrt\mu}(\rho\xi_i)$, $i\ne1$, we have
$$\left||\Upsilon|^\frac4{N-2}-U_1^\frac4{N-2}\right|\le C\frac{\mu^2}{(\mu+r_i)^4},\qquad\qquad\widehat U_1\le C\frac{\mu^\frac{N-2}2}{|\xi_i-\xi_1|^{N-2}};$$
summing over $i$ and using \eqref{kmu}, we obtain the bound
$$\frac C\mu\left(\mu^{\min\left\{\frac{N-2}2,\frac{2N+5}8\right\}}+k\mu^\frac{2N-1}4\log\frac1\mu\right)\|\phi\|_*.$$
{\bf 3)} In $D$ we have $|\Upsilon|+U_1\le C(1+|x|)^{2-N}$, so that $\left||\Upsilon|^\frac4{N-2}-U_1^\frac4{N-2}\right|\le C(1+|x|)^{-4}$, and $\widehat U_1\le\mu^\frac{N-2}2r_1^{2-N}$. If $N\ge4$, we decompose $B_{2\rho}(0)\cap D$ into the dyadic shells $\left\{2^{m-1}\sqrt\mu\le r_1<2^m\sqrt\mu\right\}$ and we use \eqref{wball} together with the bound
$$\int_{B_r(z)}\frac{\mathrm dx}{(\delta(x)+\sqrt\mu)^\frac{2N-7}4}\le Cr^\frac{2N+7}4,$$
established in the proof of Lemma \ref{tube}; we get
$$\int_{D\cap B_{2\rho}(0)}\frac{\mu^\frac{N-2}2w_*}{r_1^{N-2}}\le Ck\mu^\frac{2N-3}4\sum_{m\ge0,\,2^m\sqrt\mu\le4\rho}\left(1+\left(2^m\sqrt\mu\right)^\frac{15-2N}4\right)\le Ck\mu^\frac{2N-3}4\left(1+\mu^\frac{15-2N}8\right)\log\frac1\mu,$$
while the integral over $D\setminus B_{2\rho}(0)$ is bounded by $Ck\mu^\frac{2N-3}4$. If $N=3$, by \eqref{wball} the whole integral over $D$ is bounded by
$$Ck\mu^\frac14\mu^\frac12\int_{\mathbb R^3_+}\frac{\mathrm dx}{r_1(1+|x|)^\frac{19}4}\le Ck\mu^\frac34.$$
Since $k\le C\mu^{-\frac12}$, in all cases the contribution of $D$ is bounded by
$$\frac C\mu\left(\mu^\frac18+k\mu^\frac{N-2}2\right)\|\phi\|_*.$$
The boundary integrals are estimated in the same way, by using \eqref{integral4} and the bounds
$$\left||\Upsilon|^\frac2{N-2}-U_1^\frac2{N-2}\right|\le C\frac\mu{(\mu+r_i)^2}\quad\mbox{in }B_{\sqrt\mu}(\rho\xi_i),\qquad\qquad\left||\Upsilon|^\frac2{N-2}-U_1^\frac2{N-2}\right|\le\frac C{(1+|x|)^2}\quad\mbox{in }D,$$
and by replacing the estimate on the dyadic shells with $C\left(2^m\sqrt\mu\right)^\frac{11-2N}4$. We conclude that
$$\left|\int_{\mathbb R^N_+}\left(|\Upsilon|^\frac4{N-2}-U_1^\frac4{N-2}\right)\widetilde Z_{1,l}\phi\right|+\left|\int_{\partial\mathbb R^N_+}\left(|\Upsilon|^\frac2{N-2}-U_1^\frac2{N-2}\right)\widetilde Z_{1,l}\phi\right|\le\frac C\mu\left(\mu^\frac18+k\mu^\frac{N-2}2\right)\|\phi\|_*.$$
Furthermore, by Lemma \ref{twopoints} (with $n=N$, $p=N-2$ and $q=\frac{2N+5}4$, so that $p+q=\frac{6N-3}4>N$), each term of $w_{\mathrm{in}}$ satisfies
$$\int_{\mathbb R^N_+}\widehat U_1\frac{\mu^\frac14}{(\mu+r_j)^\frac{2N+5}4}\le\frac{C\mu^\frac{2N-3}4}{(\mu+\rho|\xi_1-\xi_j|)^\frac{2N-3}4},$$
hence
$$\left|\int_{\mathbb R^N_+}g\widetilde Z_{1,l}\right|\le\frac C\mu\|g\|_{\mathrm{in}}\int_{\mathbb R^N_+}\widehat U_1w_{\mathrm{in}}\le\frac C\mu\|g\|_{\mathrm{in}}\left(1+\mu^\frac{2N-3}4\sum_{j=2}^k\frac1{|\xi_1-\xi_j|^\frac{2N-3}4}\right)\le\frac C\mu\|g\|_{\mathrm{in}},$$
by Lemma \ref{sum} and \eqref{kmu}. Similarly, Lemma \ref{twopoints} with $n=N-1$, $p=N-2$ and $q=\frac{2N+1}4$ gives
$$\left|\int_{\partial\mathbb R^N_+}h\widetilde Z_{1,l}\right|\le\frac C\mu\|h\|_\partial.$$
Finally,
$$\left|\langle W_\lambda,\widetilde Z_{1,l}\rangle\right|\le C\int_{\mathbb R^N_+}\frac1{\lambda^\frac{N+4}2}U\left(\frac x\lambda\right)^\frac{N+2}{N-2}\frac1{\mu^\frac N2}\sum_{i=1,N}\left|Z_i\left(\frac{x-\rho\xi_1}\mu\right)\right|\mathrm dx+(\mbox{boundary terms})\le C\mu^\frac{N-4}2.$$
As for $\langle W_m,\widetilde Z_{1,l}\rangle$, we split $W_m$ into the contribution of $U_1$ and the one of $U_j$, $j\ge2$. Since $\xi_1=(1,0,\dots,0)$, we have
$$\widetilde Z_{1,\rho}=(N-2)\left(2\sqrt{N(N-1)}\right)^\frac{N-2}2\mu^{-\frac N2}Z_1\left(\frac{\cdot-\rho\xi_1}\mu\right);$$
thus, by scaling and \eqref{energyZ}, the contribution of $U_1$ to $\langle W_l,\widetilde Z_{1,l}\rangle$ {is a positive multiple, depending only on $N$, of $\frac1{\mu^2}\int_{\mathbb R^N_+}|\nabla Z_i|^2$}, where $i=1$ if $l=\rho$ and $i=N$ if $l=\mu$, while the contribution of $U_1$ to $\langle W_m,\widetilde Z_{1,l}\rangle$, $m\ne l$, vanishes, because $Z_1$ is odd and $U$, $Z_N$ are even in $x_1$. For $j\ge2$ and $m,l\in\{\rho,\mu\}$,
$$\left|\int_{\mathbb R^N_+}U_j^\frac4{N-2}\widetilde Z_{j,m}\widetilde Z_{1,l}\right|\le\frac C{\mu^2}\int_{\mathbb R^N_+}\frac1{(1+|y|)^{N+2}}\frac{\mu^{N-2}}{|\mu y+\rho(\xi_j-\xi_1)|^{N-2}}\mathrm dy\le C\frac{\mu^{N-4}}{|\xi_j-\xi_1|^{N-2}},$$
and the sum of these terms over $j\ge2$ is bounded by $C\mu^{N-4}S_k\le C\mu^{\frac{N-6}2}$; the boundary terms are analogous. Hence
$$\langle W_l,\widetilde Z_{1,l}\rangle\ge\frac1{C\mu^2},\qquad\qquad|\langle W_m,\widetilde Z_{1,l}\rangle|\le C\mu^\frac{N-6}2\quad\mbox{for }m\ne l,$$
and we obtain
$$\frac{|\mathfrak c_l|}\mu\le C\left(\|(g,h)\|_{**}+\left(\mu^\frac18+k\mu^\frac{N-2}2\right)\|\phi\|_*+k\mu^\frac{2N-3}4\frac{|\mathfrak c_\lambda|}{k\mu^\frac14}+\mu^\frac{N-2}2\frac{|\mathfrak c_m|}\mu\right),\qquad m\ne l.$$

The two steps prove the lemma, since $k\mu^\frac{2N-3}4+\mu^\frac{2N-5}4+\mu^\frac{N-2}2\to0$ by \eqref{kmu} and \eqref{kmuN}.
\end{proof}

Next, we split the Green representation of $\phi$ into the contribution of the balls $B_{\sqrt\mu}(\rho\xi_i)$ and the one of $D$. Let $G$ be the Green function of the Neumann Laplacian in $\mathbb R^N_+$, namely
$$G(x,y)=\frac1{(N-2)|\mathbb S^{N-1}|}\left(|x-y|^{2-N}+|x-\bar y|^{2-N}\right),\qquad\bar y=(y_1,\dots,-y_N),$$
so that $0<G(x,y)\le\frac C{|x-y|^{N-2}}$, and let
\begin{equation}\label{t0}
T_0\phi(x):=\int_DG(x,y)\frac{N+2}{4(N-1)}K|\Upsilon(y)|^\frac4{N-2}\phi(y)\mathrm dy+\int_{D\cap\partial\mathbb R^N_+}G(x,y)\frac N2H|\Upsilon(y)|^\frac2{N-2}\phi(y)\mathrm dy.
\end{equation}

\begin{lemma}\label{estimate}
Assume that $(\phi,\mathfrak c_\lambda,\mathfrak c_\rho,\mathfrak c_\mu)\in\mathbf Y\times\mathbb R^3$ solves \eqref{linproj} for some $(g,h)\in\mathbf X$. Then there exists $C>0$ such that, for any $j=1,\dots,k$ and $x\in\Omega_j$,
\begin{equation}\label{est}
|\phi(x)-T_0\phi(x)|\le Cw_*(x)\left(\|(g,h)\|_{**}+\frac{|\mathfrak c_\lambda|}{k\mu^\frac14}+\frac{|\mathfrak c_\rho|+|\mathfrak c_\mu|}\mu+\left(\left(\frac\mu{\mu+r_j}\right)^\frac14+(k\mu)^\frac14+k\mu^\frac34\right)\|\phi\|_*\right)
\end{equation}
and
\begin{equation}\label{t0est}
|T_0\phi(x)|\le C\varpi(x)w_*(x)\|\phi\|_*,
\end{equation}
where
$$\varpi(x):=\left\{\begin{array}{ll}(1+|x|)^{-\min\left\{\frac{2N-5}4,1\right\}}&\mbox{if }|x|\ge2\rho,\\(\delta(x)+\sqrt\mu)^\frac18&\mbox{if }|x|<2\rho\mbox{ and }N\ge4,\\1&\mbox{if }|x|<2\rho\mbox{ and }N=3.\end{array}\right.$$
\end{lemma}

Note that $(k\mu)^\frac14+k\mu^\frac34\to0$ by \eqref{kmu} and \eqref{kmuN}.

\begin{proof}
By Green's representation formula,
\begin{eqnarray*}
\phi(x)&=&\int_{\mathbb R^N_+}G(x,y)\left(\frac{N+2}{4(N-1)}K|\Upsilon|^\frac4{N-2}\phi-g-\left(\mathfrak c_\lambda W_\lambda+\mathfrak c_\rho W_\rho+\mathfrak c_\mu W_\mu\right)_{\mathrm{in}}\right)(y)\mathrm dy\\
&&+\int_{\partial\mathbb R^N_+}G(x,y)\left(\frac N2H|\Upsilon|^\frac2{N-2}\phi-h-\left(\mathfrak c_\lambda W_\lambda+\mathfrak c_\rho W_\rho+\mathfrak c_\mu W_\mu\right)_\partial\right)(y)\mathrm dy.
\end{eqnarray*}
The terms involving $g$ and $h$ are estimated by applying Lemma \ref{green} to each term of $w_{\mathrm{in}}$ and $w_\partial$, with $\alpha=\frac{2N+5}4\in(2,N)$ and $\beta=\frac{2N+1}4\in(1,N-1)$: they are bounded by $C\|(g,h)\|_{**}w_*(x)$. Since
$$|(W_\lambda)_{\mathrm{in}}|\le\frac C{(1+|y|)^{N+2}},\qquad\qquad|(W_\lambda)_\partial|\le\frac C{(1+|y|)^N},$$
the corresponding terms are bounded by
$$C|\mathfrak c_\lambda|(1+|x|)^{2-N}\le C\frac{|\mathfrak c_\lambda|}{k\mu^\frac14}w_*(x),$$
by \eqref{wstar} and since $\frac{2N-3}4\le N-2$. Since
$$|(W_l)_{\mathrm{in}}|\le C\sum_j\frac{\mu^\frac N2}{(\mu+|y-\rho\xi_j|)^{N+2}},\qquad|(W_l)_\partial|\le C\sum_j\frac{\mu^\frac{N-2}2}{(\mu+|y-\rho\xi_j|)^N},$$
Lemma \ref{green} shows that the corresponding terms are bounded by
$$C\frac{|\mathfrak c_\rho|+|\mathfrak c_\mu|}\mu\sum_j\frac{\mu^\frac{N-2}2}{(\mu+|x-\rho\xi_j|)^{N-2}}\le C\frac{|\mathfrak c_\rho|+|\mathfrak c_\mu|}\mu w_*(x),$$
because
$$\frac{\mu^\frac{N-2}2}{(\mu+r)^{N-2}}=\left(\frac\mu{\mu+r}\right)^\frac{2N-5}4\frac{\mu^\frac14}{(\mu+r)^\frac{2N-3}4}.$$
It remains to estimate the terms involving $\phi$. The contribution of $D$ is $T_0\phi(x)$, so we only have to consider the balls. In $B_{\sqrt\mu}(\rho\xi_i)$ we have
$$|\Upsilon|^\frac4{N-2}\le C\frac{\mu^2}{(\mu+r_i)^4},\qquad|\Upsilon|^\frac2{N-2}\le C\frac\mu{(\mu+r_i)^2},\qquad w_*\le C\left(\frac{\mu^\frac14}{(\mu+r_i)^\frac{2N-3}4}+k\mu^\frac14\right),$$
by \eqref{sumu} and \eqref{wball}. By Lemma \ref{green}, applied with $\alpha=\frac{2N+13}4$ and $\beta=\frac{2N+5}4$ (using the variant for $\alpha>N$, $\beta>N-1$ when needed; no borderline case occurs),
\begin{eqnarray*}
&&\int_{B_{\sqrt\mu}(\rho\xi_i)}\frac{\mu^\frac94\,\mathrm dy}{|x-y|^{N-2}(\mu+r_i(y))^\frac{2N+13}4}+\int_{\partial\mathbb R^N_+\cap B_{\sqrt\mu}(\rho\xi_i)}\frac{\mu^\frac54\,\mathrm dy}{|x-y|^{N-2}(\mu+r_i(y))^\frac{2N+5}4}\\
&\le&C\left(\frac\mu{\mu+r_i(x)}\right)^\frac14\frac{\mu^\frac14}{(\mu+r_i(x))^\frac{2N-3}4};
\end{eqnarray*}
indeed, Lemma \ref{green} bounds the left-hand side by the right-hand side with the exponent $\frac14$ replaced by $\frac{2N-5}4$, $1$ or $2$, depending on $N$. As for the term $k\mu^\frac14$ in the bound for $w_*$, in $B_{\sqrt\mu}(\rho\xi_i)$ we have
$$k\mu^\frac14\frac{\mu^2}{(\mu+r_i)^4}\le Ck\mu^{\min\left\{2,\frac{2N-3}4\right\}}\frac{\mu^\frac14}{(\mu+r_i)^\frac{2N+5}4},$$
$$k\mu^\frac14\frac\mu{(\mu+r_i)^2}\le Ck\mu^{\min\left\{1,\frac{2N-3}4\right\}}\frac{\mu^\frac14}{(\mu+r_i)^\frac{2N+1}4};$$
hence, by Lemma \ref{green} (with $\alpha=\frac{2N+5}4$ and $\beta=\frac{2N+1}4$), its contribution is bounded by $Ck\mu^\frac34$ times the $i$-th term of $w_*(x)$. Finally, for $x\in\Omega_j$ and $i\ne j$ we have $\mu+r_i(x)\ge\frac\rho2|\xi_i-\xi_j|\ge\frac1{Ck}$, so that
$$\left(\frac\mu{\mu+r_i(x)}\right)^\frac14\le C(k\mu)^\frac14.$$
Summing over $i$, we see that the contribution of the balls is bounded by
$$C\left(\left(\frac\mu{\mu+r_j}\right)^\frac14+(k\mu)^\frac14+k\mu^\frac34\right)w_*(x)\|\phi\|_*,$$
which proves \eqref{est}.

To prove \eqref{t0est}, recall that $|\Upsilon(y)|\le C(1+|y|)^{2-N}$ in $D$, by \eqref{sumu}, and that $w_*$ is estimated by \eqref{wball}. Hence
$$|T_0\phi(x)|\le Ck\mu^\frac14\|\phi\|_*\left(\int_{\mathbb R^N_+}\frac{\mathrm dy}{|x-y|^{N-2}(1+|y|)^\frac{2N+13}4}+\int_{\partial\mathbb R^N_+}\frac{\mathrm dy}{|x-y|^{N-2}(1+|y|)^\frac{2N+5}4}+I(x)\right),$$
where
$$I(x):=\int_{\mathbb R^N_+\cap B_{2\rho}(0)}\frac{\mathrm dy}{|x-y|^{N-2}(\delta(y)+\sqrt\mu)^\frac{2N-7}4}+\int_{\partial\mathbb R^N_+\cap B_{2\rho}(0)}\frac{\mathrm dy}{|x-y|^{N-2}(\delta(y)+\sqrt\mu)^\frac{2N-7}4}.$$
By Lemma \ref{green} (with $\mu=1$), the first two integrals are bounded by $C(1+|x|)^{-\min\left\{N-2,\frac{2N+1}4\right\}}$. If $N=3$, the densities in $I(x)$ are bounded and supported in $B_{2\rho}(0)$, hence $I(x)\le C(1+|x|)^{-1}$; therefore, by \eqref{wstar},
$$|T_0\phi(x)|\le Ck\mu^\frac14(1+|x|)^{-1}\|\phi\|_*\le C(1+|x|)^{-\frac14}w_*(x)\|\phi\|_*.$$
If $N\ge4$, by \eqref{tube2} and \eqref{tube3} (with $a=\frac{2N-7}4\in(0,N-2)$ and $\gamma=\frac18<\min\{1,a\}$) we have
$$I(x)\le C(\delta(x)+\sqrt\mu)^{\frac18-\frac{2N-7}4}\quad\mbox{if }|x|<6\rho,\qquad\qquad I(x)\le C|x|^{2-N}\quad\mbox{if }|x|\ge6\rho.$$
Comparing with the lower bound in \eqref{wstar}, we get $|T_0\phi(x)|\le C(\delta(x)+\sqrt\mu)^\frac18w_*(x)\|\phi\|_*$ if $|x|<2\rho$ (since $\delta+\sqrt\mu\le C$ and $\frac{2N-7}4\ge\frac14$), $|T_0\phi(x)|\le Cw_*(x)\|\phi\|_*$ if $2\rho\le|x|<6\rho$, and
$$|T_0\phi(x)|\le Ck\mu^\frac14(1+|x|)^{-\min\left\{N-2,\frac{2N+1}4\right\}}\|\phi\|_*\le C(1+|x|)^{-\min\left\{\frac{2N-5}4,1\right\}}w_*(x)\|\phi\|_*\qquad\mbox{if }|x|\ge6\rho.$$
\end{proof}

\begin{proof}[Proof of Proposition \ref{lin}]
By Lemma \ref{c}, it is enough to prove the a priori estimate $\|\phi\|_*\le C\|(g,h)\|_{**}$ for the solutions to \eqref{linproj} in $\mathbf Y\times\mathbb R^3$. We first show how existence and uniqueness follow from this estimate. Let $\mathbf H$ be the closed subspace of $\mathcal D^{1,2}\left(\mathbb R^N_+\right)$ of the functions which satisfy \eqref{phisym}, \eqref{phisym2} and the orthogonality conditions
$$\langle W_\lambda,\phi\rangle=\langle W_\rho,\phi\rangle=\langle W_\mu,\phi\rangle=0,$$
endowed with the scalar product $\int_{\mathbb R^N_+}\nabla\phi\cdot\nabla\psi$; note that $W_\lambda$, $W_\rho$ and $W_\mu$ define bounded linear functionals on $\mathcal D^{1,2}\left(\mathbb R^N_+\right)$, since they are bounded and decay fast enough at infinity. Testing \eqref{linproj} against $\psi\in\mathbf H$, the terms involving the constants $\mathfrak c$ disappear and we get
\begin{eqnarray*}
&&\int_{\mathbb R^N_+}\nabla\phi\cdot\nabla\psi-\int_{\mathbb R^N_+}\frac{N+2}{4(N-1)}K|\Upsilon|^\frac4{N-2}\phi\psi-\int_{\partial\mathbb R^N_+}\frac N2H|\Upsilon|^\frac2{N-2}\phi\psi\\
&=&-\int_{\mathbb R^N_+}g\psi-\int_{\partial\mathbb R^N_+}h\psi\qquad\forall\psi\in\mathbf H.
\end{eqnarray*}
Conversely, if $\phi\in\mathbf H$ satisfies this identity, then \eqref{linproj} holds for suitable $\mathfrak c_\lambda$, $\mathfrak c_\rho$, $\mathfrak c_\mu$, because all the data are invariant under the symmetries \eqref{phisym} and \eqref{phisym2}, and the orthogonal complement of $\mathbf H$ in the space of symmetric functions is spanned by the Riesz representatives of $W_\lambda$, $W_\rho$, $W_\mu$. By the Riesz representation theorem, the identity can be written as $\phi-\mathcal K\phi=\mathcal F$, where $\mathcal F\in\mathbf H$ depends linearly on $(g,h)$ and $\mathcal K:\mathbf H\to\mathbf H$ is compact. Indeed, for fixed $k$,
$$|\Upsilon|^\frac4{N-2}\in L^\frac N2\left(\mathbb R^N_+\right),\qquad\qquad|\Upsilon|^\frac2{N-2}\in L^{N-1}\left(\partial\mathbb R^N_+\right)$$
can be approximated in these norms by bounded functions with compact support, and the embeddings of $\mathcal D^{1,2}\left(\mathbb R^N_+\right)$ into $L^2_{\mathrm{loc}}\left(\overline{\mathbb R^N_+}\right)$ and into $L^2_{\mathrm{loc}}\left(\partial\mathbb R^N_+\right)$ are compact.

If $\phi\in\mathbf H$ solves the homogeneous problem, then, by elliptic regularity and by the Green representation formula used in the proof of Lemma \ref{estimate}, iterated a finite number of times starting from $\phi\in L^\frac{2N}{N-2}\left(\mathbb R^N_+\right)$, $\phi$ is bounded and
$$|\phi(x)|\le\frac{C_k}{(1+|x|)^\frac{2N-3}4}.$$
Since, for fixed $k$, $w_*$ is bounded from below by $\frac1{C_k}(1+|x|)^{-\frac{2N-3}4}$, we get $\|\phi\|_*<+\infty$, that is, $\phi\in\mathbf Y$, and the a priori estimate gives $\phi=0$. By the Fredholm alternative, for any $(g,h)\in\mathbf X$ there exists a unique solution $\phi\in\mathbf H$. It belongs to $\mathbf Y$ by the same argument, since for fixed $k$
$$|g(x)|\le\frac{C_k}{(1+|x|)^\frac{2N+5}4},\qquad\qquad|h(x)|\le\frac{C_k}{(1+|x|)^\frac{2N+1}4},$$
and it satisfies the estimate. We refer to \cite{dmpp11} for a similar argument.

It remains to prove the a priori estimate. Assume by contradiction that there exist $k_n\to+\infty$ and solutions $\phi^n$, $\mathfrak c_\lambda^n$, $\mathfrak c_\rho^n$, $\mathfrak c_\mu^n$ to \eqref{linproj}, with data $(g^n,h^n)$, such that $\|(g^n,h^n)\|_{**}\to0$ and $\|\phi^n\|_*=1$. By Lemma \ref{c},
$$\frac{|\mathfrak c_\lambda^n|}{k_n\mu_n^{1/4}}+\frac{|\mathfrak c_\rho^n|+|\mathfrak c_\mu^n|}{\mu_n}\underset{n\to+\infty}\to0.$$
We drop the index $n$ from $k$ and $\mu$. The proof consists of three steps.\\\\
{\bf \emph{Step 1: the scale of the negative bubbles.}} Let $\widetilde\phi^n(y):=\mu^\frac{N-2}2\phi^n(\mu y+\rho\xi_1)$. By \eqref{wball},
$$|\widetilde\phi^n(y)|\le C\left((1+|y|)^{-\frac{2N-3}4}+k\mu^\frac{2N-3}4\right)\qquad\mbox{for }\mu y+\rho\xi_1\in B_{\sqrt\mu}(\rho\xi_1)\cap\Omega_1,$$
with $k\mu^\frac{2N-3}4\to0$. Moreover,
$$\mu^2|\Upsilon(\mu y+\rho\xi_1)|^\frac4{N-2}\to U(y)^\frac4{N-2},\qquad\qquad\mu|\Upsilon(\mu y+\rho\xi_1)|^\frac2{N-2}\to U(y)^\frac2{N-2}$$
locally uniformly, because $\Upsilon=-U_1+V$ with $|V|\le C$ near $\rho\xi_1$, by \eqref{sumu}. The rescaled right-hand side of \eqref{linproj} also tends to $0$ locally uniformly. Indeed, for $|y|\le R$ we have
$$\mu^\frac{N+2}2w_{\mathrm{in}}(\mu y+\rho\xi_1)+\mu^\frac N2w_\partial(\mu y+\rho\xi_1)\le C_R,\qquad\mu^\frac{N+2}2|(W_\lambda)_{\mathrm{in}}|+\mu^\frac N2|(W_\lambda)_\partial|\le C\mu^\frac N2,$$
$$\mu^\frac{N+2}2|(W_l)_{\mathrm{in}}(\mu y+\rho\xi_1)|+\mu^\frac N2|(W_l)_\partial(\mu y+\rho\xi_1)|\le\frac{C_R}\mu,$$
while $\|(g^n,h^n)\|_{**}\to0$,
$$\mu^\frac N2|\mathfrak c^n_\lambda|=k\mu^\frac{2N+1}4\frac{|\mathfrak c^n_\lambda|}{k\mu^\frac14}\to0\qquad\mbox{and}\qquad\frac{|\mathfrak c^n_\rho|+|\mathfrak c^n_\mu|}\mu\to0.$$
Hence, up to a subsequence, $\widetilde\phi^n\to\widetilde\phi$ in $C^1_{\mathrm{loc}}\left(\overline{\mathbb R^N_+}\right)$, where $\widetilde\phi$ solves $\widehat{\mathcal L}\widetilde\phi=0$, satisfies $|\widetilde\phi(y)|\le C(1+|y|)^{-\frac{2N-3}4}$, and satisfies \eqref{phisym2}, because $\xi_1=(1,0,\dots,0)$. Since $\langle W_l,\phi^n\rangle=0$ and, by symmetry, $\langle W_l,\phi^n\rangle$ is $k$ times the contribution of $U_1$, dominated convergence shows that $\widetilde\phi$ satisfies \eqref{ortzn} and \eqref{ortz1}. By Lemma \ref{linsol}, $\widetilde\phi\equiv0$. Since $\mu^\frac{N-2}2w_*(\mu y+\rho\xi_1)\ge\frac1C(1+R)^{-\frac{2N-3}4}$ for $|y|\le R$, by symmetry we get, for any fixed $R>0$,
\begin{equation}\label{step1}
\sup_j\sup_{B_{R\mu}(\rho\xi_j)}\frac{|\phi^n|}{w_*}\underset{n\to+\infty}\to0.
\end{equation}
\item \emph{Step 2: the scale of $U_0$.} Let $\chi^n:=\frac{\phi^n}{k\mu^{1/4}}$. By \eqref{wstar}, for $x\in\Omega_j$,
\begin{equation}\label{chibound}
|\chi^n(x)|\le b(x)+e_n(x),\qquad b(x):=\frac C{(1+|x|)^\frac{2N-3}4}+\frac{C\chi_{B_{2\rho}(0)}(x)}{\delta(x)^\frac{2N-7}4},\qquad e_n(x):=\frac{C\chi_{B_{2\rho}(0)}(x)}{k(\mu+r_j(x))^\frac{2N-3}4}
\end{equation}
(when $N=3$, the second term in $b$ is bounded). Since $r_j(x)\ge\delta(x)$, we have $e_n\le\frac C{k\delta^{(2N-3)/4}}$ in $B_{2\rho}(0)$, so that $e_n\to0$ uniformly on compact subsets of $\overline{\mathbb R^N_+}\setminus\Gamma$ and, by \eqref{tube1}, $e_n\to0$ in $L^1_{\mathrm{loc}}\left(\overline{\mathbb R^N_+}\right)$ and in $L^1_{\mathrm{loc}}\left(\partial\mathbb R^N_+\right)$, because $\frac{2N-3}4<N-2$. Similarly, $b\in L^1_{\mathrm{loc}}\left(\overline{\mathbb R^N_+}\right)\cap L^1_{\mathrm{loc}}\left(\partial\mathbb R^N_+\right)$. In particular, the sequence $(\chi^n)$ is uniformly integrable on compact subsets of $\overline{\mathbb R^N_+}$ and of $\partial\mathbb R^N_+$.

The function $\chi^n$ satisfies
$$\Delta\chi^n+V_n\chi^n=f_n\quad\mbox{in }\mathbb R^N_+,\qquad\partial_{x_N}\chi^n+{Q_n}\chi^n=h_n\quad\mbox{on }\partial\mathbb R^N_+,$$
where $V_n:=\frac{N+2}{4(N-1)}K|\Upsilon|^\frac4{N-2}$, ${Q_n}:=\frac N2H|\Upsilon|^\frac2{N-2}$ and
$$(f_n,h_n):=\frac1{k\mu^{1/4}}\left((g^n,h^n)+\mathfrak c^n_\lambda W_\lambda+\mathfrak c^n_\rho W_\rho+\mathfrak c^n_\mu W_\mu\right).$$
Let $K_0\subset\overline{\mathbb R^N_+}\setminus\Gamma$ be compact. On $K_0$, $\sum_{i\ge1}U_i\to0$ uniformly (by \eqref{sD} if $N\ge4$, and by \eqref{sumu3} if $N=3$), so that
$$V_n\to V:=\frac{N+2}{4(N-1)}KU_0^\frac4{N-2},\qquad\qquad {Q_n\to Q}:=\frac N2HU_0^\frac2{N-2}$$
uniformly on $K_0$. Moreover, $f_n,h_n\to0$ uniformly on $K_0$, because there
$$w_{\mathrm{in}}+w_\partial\le C_{K_0}k\mu^\frac14,\qquad|W_\lambda|\le C,\qquad|W_\rho|+|W_\mu|\le C_{K_0}k\mu^\frac N2,$$
while
$$\|(g^n,h^n)\|_{**}+\frac{|\mathfrak c^n_\lambda|}{k\mu^\frac14}+\frac{|\mathfrak c^n_\rho|+|\mathfrak c^n_\mu|}\mu\to0.$$
Since $|\chi^n|\le b+e_n$ is bounded in a neighborhood of $K_0$, uniformly in $n$, elliptic estimates up to the boundary give a uniform bound for $\chi^n$ in $C^{1,\beta}(K_0)$, for some $\beta\in(0,1)$. By a diagonal argument, up to a subsequence, $\chi^n\to\chi$ in $C^1_{\mathrm{loc}}\left(\overline{\mathbb R^N_+}\setminus\Gamma\right)$, where $\chi\in C^2\left(\mathbb R^N_+\right)\cap C^1\left(\overline{\mathbb R^N_+}\setminus\Gamma\right)$ satisfies $|\chi|\le b$ and
$$\Delta\chi+V\chi=0\quad\mbox{in }\mathbb R^N_+,\qquad\partial_{x_N}\chi+{Q}\chi=0\quad\mbox{on }\partial\mathbb R^N_+\setminus\Gamma.$$
Moreover, by Vitali's theorem, $\chi^n\to\chi$ in $L^1_{\mathrm{loc}}\left(\overline{\mathbb R^N_+}\right)$ and in $L^1_{\mathrm{loc}}\left(\partial\mathbb R^N_+\right)$.

Since $b\le C\left(1+\delta^{-a}\right)$ in $B_{2\rho}(0)$, with $a=\frac{2N-7}4\le\frac{N-3}2$ if $N\ge4$ and $a=0$ if $N=3$, Lemma \ref{removable} shows that $\chi\in H^1_{\mathrm{loc}}\left(\overline{\mathbb R^N_+}\right)$ is a weak solution to the linearized problem at $U_0$ in the whole $\overline{\mathbb R^N_+}$; by elliptic regularity for the Neumann problem (see for instance \cite{lieb}), $\chi\in C^2\left(\overline{\mathbb R^N_+}\right)$. Thus $\chi(x)=\lambda^{-\frac{N-2}2}\Phi\left(\frac x\lambda\right)$, where $\widehat{\mathcal L}\Phi=0$ and $|\Phi(x)|\le C(1+|x|)^{-\frac{2N-3}4}$, because $|\chi|\le b$. Since each $\chi^n$ is invariant under the rotation of angle $\frac{2\pi}{k_n}$ in the $(x_1,x_2)$-plane and $\chi^n\to\chi$ in $L^1_{\mathrm{loc}}$, the function $\chi$ is invariant under all the rotations in that plane. It also satisfies \eqref{phisym2} and, passing to the limit in $\langle W_\lambda,\chi^n\rangle=0$ (which is possible by the uniform integrability of $(\chi^n)$ and the decay of $W_\lambda$), the rescaled orthogonality condition \eqref{ortzn}. By Lemma \ref{linsol}, $\chi\equiv0$. Therefore
\begin{equation}\label{step2}
\chi^n\underset{n\to+\infty}\to0\qquad\mbox{uniformly on compact subsets of }\overline{\mathbb R^N_+}\setminus\Gamma.
\end{equation}

When $N=3$ we also need a uniform convergence near $\Gamma$, which we obtain through $T_0$. By \eqref{est} and Lemma \ref{c},
$$\left|\chi^n-\frac{T_0\phi^n}{k\mu^{1/4}}\right|\le C\left(o(1)+\left(\frac\mu{\mu+r_j}\right)^\frac14\right)(b+e_n),$$
and the right-hand side tends to $0$ in $L^1_{\mathrm{loc}}\left(\overline{\mathbb R^3_+}\right)$: for the term $\left(\frac\mu{\mu+r_j}\right)^\frac14b$ we use dominated convergence, since $\frac\mu{\mu+r_j(x)}\le\frac\mu{\delta(x)}\to0$ for $x\notin\Gamma$. On the other hand, $\frac{T_0\phi^n}{k\mu^{1/4}}$ is given by \eqref{t0} with $\chi^n$ in place of $\phi$. Since $b$ is bounded when $N=3$, {and $e_n\le\frac C{k\mu^{3/8}}\to0$ in $D$ (because $r_j\ge\sqrt\mu$ there),} the densities $\chi_D|\Upsilon|^4\chi^n$ and $\chi_D|\Upsilon|^2\chi^n$ are bounded in $L^s_{\mathrm{loc}}$ for $s\in\left(2,\frac83\right)$, both in $\mathbb R^3_+$ and on $\partial\mathbb R^3_+$, and they decay like $(1+|y|)^{-\frac{19}4}$ and $(1+|y|)^{-\frac{11}4}$, respectively, by \eqref{sumu} and \eqref{chibound}. By H\"older's inequality and scaling, for $s\in\left(\frac32,3\right)$ and $x,x'\in\mathbb R^3$,
$$\left\|\frac1{|x-\cdot|}-\frac1{|x'-\cdot|}\right\|_{L^{s'}(\mathbb R^3)}=C|x-x'|^{2-\frac3s},$$
and, for $s>2$ and $x,x'\in\overline{\mathbb R^3_+}$, the $L^{s'}$ norm of the same difference on the plane $\partial\mathbb R^3_+$ is at most $C|x-x'|^{1-\frac2s}$; the same holds for the reflected kernel $|x-\bar y|^{-1}$. Hence the functions $\frac{T_0\phi^n}{k\mu^{1/4}}$ are equibounded and equicontinuous on compact sets. Up to a subsequence they converge locally uniformly, and their limit coincides a.e. with the limit of $\chi^n$, that is, with $0$. Hence, if $N=3$,
\begin{equation}\label{step2N3}
\frac{T_0\phi^n}{k\mu^{1/4}}\underset{n\to+\infty}\to0\qquad\mbox{uniformly on compact subsets of }\overline{\mathbb R^3_+}.
\end{equation}
{\bf\emph{Step 3: conclusion.} } Fix $R>1$ and $\varepsilon\in(0,\rho)$. By \eqref{est} and Lemma \ref{c}, for $x\in\Omega_j$,
$$\frac{|\phi^n(x)|}{w_*(x)}\le o(1)+C\left(\frac\mu{\mu+r_j}\right)^\frac14+\frac{|T_0\phi^n(x)|}{w_*(x)}.$$
If $r_j<R\mu$ we use \eqref{step1}; if $r_j\ge R\mu$, the second term is at most $CR^{-\frac14}$. If $|x|\ge R$, the last term is at most $CR^{-\min\left\{\frac{2N-5}4,1\right\}}$, by \eqref{t0est}. If $|x|<R$ and $N=3$, the last term is $o(1)$, by \eqref{step2N3} and since $w_*\ge\frac1Ck\mu^\frac14$ on $B_R(0)$, by \eqref{wstar}. If $|x|<R$ and $N\ge4$, then on $\{\delta<\varepsilon\}\subset B_{2\rho}(0)$ the last term is at most $C(\varepsilon+\sqrt\mu)^\frac18$, by \eqref{t0est}, while on $\{\delta\ge\varepsilon\}$ we directly have, by \eqref{wstar} and \eqref{step2},
$$\frac{|\phi^n|}{w_*}=\frac{k\mu^\frac14|\chi^n|}{w_*}\le C|\chi^n|=o(1).$$
Therefore
$$1=\|\phi^n\|_*\le o(1)+CR^{-\frac14}+CR^{-\min\left\{\frac{2N-5}4,1\right\}}+C\varepsilon^\frac18,$$
which gives a contradiction if $R$ is large and $\varepsilon$ is small.

\end{proof}

We now consider the nonlinear projected problem
\begin{equation}\label{nonlinproj}
\mathcal E+\mathcal L\phi+\mathcal N(\phi)=\mathfrak c_\lambda W_\lambda+\mathfrak c_\rho W_\rho+\mathfrak c_\mu W_\mu.
\end{equation}

\begin{lemma}\label{nonlinest}
There exists $C>0$ such that, if $k\mu^\frac14\|\phi\|_*\le1$ and $k\mu^\frac14\|\phi_i\|_*\le1$, $i=1,2$, then
\begin{eqnarray*}
\|\mathcal N(\phi)\|_{**}&\le&C\left(k\mu^\frac14\|\phi\|_*\right)^{\min\left\{1,\frac2{N-2}\right\}}\|\phi\|_*,\\
\|\mathcal N(\phi_1)-\mathcal N(\phi_2)\|_{**}&\le&C\left(k\mu^\frac14\left(\|\phi_1\|_*+\|\phi_2\|_*\right)\right)^{\min\left\{1,\frac2{N-2}\right\}}\|\phi_1-\phi_2\|_*.
\end{eqnarray*}
\end{lemma}

\begin{proof}
Let $N\ge4$. Since $\frac2{N-2}\le1$, we have the pointwise bounds
$$|\mathcal N_{\mathrm{in}}(\phi)|\le C\left(|\Upsilon|^\frac2{N-2}+|\phi|^\frac2{N-2}\right)|\phi|^\frac N{N-2},\qquad|\mathcal N_\partial(\phi)|\le C|\phi|^\frac N{N-2}.$$
It is then enough to show that
\begin{equation}\label{nlweights}
|\Upsilon|^\frac2{N-2}w_*^\frac N{N-2}\le C\left(k\mu^\frac14\right)^\frac2{N-2}w_{\mathrm{in}},\qquad w_*^\frac{N+2}{N-2}\le C\left(k\mu^\frac14\right)^\frac4{N-2}w_{\mathrm{in}},\qquad w_*^\frac N{N-2}\le C\left(k\mu^\frac14\right)^\frac2{N-2}w_\partial,
\end{equation}
because then, using $k\mu^\frac14\|\phi\|_*\le1$, we get
$$\|\mathcal N(\phi)\|_{**}\le C\left(k\mu^\frac14\right)^\frac2{N-2}\|\phi\|_*^\frac N{N-2}.$$
In $B_{\sqrt\mu}(\rho\xi_j)$, by \eqref{wstar} and \eqref{wball} we have, with $r=r_j$,
$$w_*\le C\frac{\mu^\frac14}{(\mu+r)^\frac{2N-3}4},\qquad\qquad|\Upsilon|^\frac2{N-2}\le C\frac\mu{(\mu+r)^2},$$
and a direct computation gives
$$\frac{|\Upsilon|^\frac2{N-2}w_*^\frac N{N-2}}{\mu^\frac14(\mu+r)^{-\frac{2N+5}4}}\le C\left(\frac\mu{\mu+r}\right)^\frac{2N-3}{2(N-2)},\qquad\frac{w_*^\frac{N+2}{N-2}}{\mu^\frac14(\mu+r)^{-\frac{2N+5}4}}\le C\left(\frac\mu{\mu+r}\right)^\frac1{N-2},$$
$$\frac{w_*^\frac N{N-2}}{\mu^\frac14(\mu+r)^{-\frac{2N+1}4}}\le C\left(\frac\mu{\mu+r}\right)^\frac1{2(N-2)},$$
so that \eqref{nlweights} holds there even without the factors $k\mu^\frac14$. In $D\cap B_{2\rho}(0)$ we have
$$|\Upsilon|\le C,\qquad\qquad w_*\le\frac{Ck\mu^\frac14}{(\delta+\sqrt\mu)^\frac{2N-7}4},$$
by \eqref{sumu} and \eqref{wball}, and $w_{\mathrm{in}}$, $w_\partial$ are bounded from below by \eqref{winwdtube}. Since $\delta+\sqrt\mu\le C$, \eqref{nlweights} follows from the elementary inequalities
$$\frac{2N-7}4\cdot\frac N{N-2}\le\frac{2N+1}4,\qquad\frac{2N-7}4\cdot\frac{N+2}{N-2}\le\frac{2N+1}4,\qquad\frac{2N-7}4\cdot\frac N{N-2}\le\frac{2N-3}4.$$
Outside $B_{2\rho}(0)$ we have
$$|\Upsilon|\le\frac C{(1+|x|)^{N-2}},\qquad\qquad w_*\le\frac{Ck\mu^\frac14}{(1+|x|)^\frac{2N-3}4},$$
and $w_{\mathrm{in}}$, $w_\partial$ are bounded from below by \eqref{winwd}; then \eqref{nlweights} follows from
$$2+\frac{2N-3}4\cdot\frac N{N-2}\ge\frac{2N+5}4,\qquad\frac{2N-3}4\cdot\frac{N+2}{N-2}\ge\frac{2N+5}4,\qquad\frac{2N-3}4\cdot\frac N{N-2}\ge\frac{2N+1}4,$$
which are elementary to check (for instance, the last one amounts to $2N^2-3N\ge2N^2-3N-2$).

Let $N=3$. Then
$$|\mathcal N_{\mathrm{in}}(\phi)|\le C\left(|\Upsilon|^3\phi^2+|\phi|^5\right),\qquad\qquad|\mathcal N_\partial(\phi)|\le C\left(|\Upsilon|\phi^2+|\phi|^3\right),$$
and, by Lemma \ref{weights}, one checks region by region that
$$|\Upsilon|^3w_*^2\le Ck\mu^\frac14w_{\mathrm{in}},\qquad w_*^5\le C(k\mu^\frac14)^4w_{\mathrm{in}},\qquad|\Upsilon|w_*^2\le Ck\mu^\frac14w_\partial,\qquad w_*^3\le C(k\mu^\frac14)^2w_\partial.$$
For instance, in $B_{\sqrt\mu}(\rho\xi_j)$, where $|\Upsilon|\le C(U_j+1)$, we have, up to multiplicative constants,
$$U_j^3\frac{\mu^\frac12}{(\mu+r_j)^\frac32}=\left(\frac\mu{\mu+r_j}\right)^\frac74\frac{\mu^\frac14}{(\mu+r_j)^\frac{11}4},\qquad U_j^3(k\mu^\frac14)^2\le k\mu^\frac14\cdot k\mu^\frac74(\mu+r_j)^{-3}\le k\mu^\frac14\frac{\mu^\frac14}{(\mu+r_j)^\frac{11}4};$$
outside the balls we have $|\Upsilon|\le\frac C{1+|x|}$, and the estimates follow from \eqref{wstar}, \eqref{winwd} and $\mu+r_j\le C(1+|x|)$. The claim follows since $k\mu^\frac14\|\phi\|_*\le1$.

The Lipschitz estimates follow in the same way from the above weight inequalities and from the pointwise bounds
$$|\mathcal N_{\mathrm{in}}(\phi_1)-\mathcal N_{\mathrm{in}}(\phi_2)|\le C\left(|\Upsilon|^\frac2{N-2}+s^\frac2{N-2}\right)s^\frac2{N-2}|\phi_1-\phi_2|,\qquad|\mathcal N_\partial(\phi_1)-\mathcal N_\partial(\phi_2)|\le Cs^\frac2{N-2}|\phi_1-\phi_2|$$
if $N\ge4$, and
$$|\mathcal N_{\mathrm{in}}(\phi_1)-\mathcal N_{\mathrm{in}}(\phi_2)|\le C\left(|\Upsilon|^3+s^3\right)s|\phi_1-\phi_2|,\qquad|\mathcal N_\partial(\phi_1)-\mathcal N_\partial(\phi_2)|\le C(|\Upsilon|+s)s|\phi_1-\phi_2|$$
if $N=3$, where $s:=|\phi_1|+|\phi_2|$. These bounds follow from the mean value theorem applied to the functions $t\mapsto|t|^\frac4{N-2}t$ and $t\mapsto|t|^\frac2{N-2}t$, whose derivatives are H\"older continuous with exponents $\min\left\{1,\frac4{N-2}\right\}$ and $\frac2{N-2}$ when $N\ge4$, and locally Lipschitz continuous when $N=3$. Using $|\phi_i|\le\|\phi_i\|_*w_*$, we conclude as before.
\end{proof}

\begin{proposition}\label{nonlin}
If $k$ is large enough, then for any $(\lambda,\rho,\widetilde\mu)$ as above there exists a unique solution $(\phi,\mathfrak c_\lambda,\mathfrak c_\rho,\mathfrak c_\mu)\in\mathbf Y\times\mathbb R^3$ to \eqref{nonlinproj} with $\|\phi\|_*\le2C_0\|\mathcal E\|_{**}$, {where $C_0$ is the constant $C$ given by Proposition \ref{lin},} and it satisfies
$$\|\phi\|_*+\frac{|\mathfrak c_\lambda|}{k\mu^\frac14}+\frac{|\mathfrak c_\rho|+|\mathfrak c_\mu|}\mu\le C\mu^{\min\left\{\frac{2N-5}4,\frac{2N-1}8\right\}},\qquad k\mu^\frac14\|\phi\|_*\le Ck\mu^{\frac14+\min\left\{\frac{2N-5}4,\frac{2N-1}8\right\}}\underset{k\to+\infty}\to0.$$
Moreover, the map $(\lambda,\rho,\widetilde\mu)\mapsto\phi$ is of class $C^1$.
\end{proposition}

Note that
$$k\mu^{\frac14+\min\left\{\frac{2N-5}4,\frac{2N-1}8\right\}}=\left\{\begin{array}{ll}k\mu^\frac12&\mbox{if }N=3,\\k\mu&\mbox{if }N=4,\\k\mu^\frac{2N+1}8&\mbox{if }N\ge5,\end{array}\right.$$
which tends to $0$ by \eqref{kmu} and \eqref{kmuN}.

\begin{proof}
Let $\mathcal T:\mathbf X\to\mathbf Y$ be the linear operator given by Proposition \ref{lin}, $\mathcal T(g,h)=\phi$, so that $\|\mathcal T(g,h)\|_*\le C_0\|(g,h)\|_{**}${, with $C_0$ as in the statement}. Problem \eqref{nonlinproj} is equivalent to the fixed point problem
$$\phi=\mathcal A(\phi):=\mathcal T\left(-\mathcal E-\mathcal N(\phi)\right),$$
which makes sense since $\mathcal E$ and $\mathcal N(\phi)$ satisfy \eqref{gsym} and \eqref{hsym} whenever $\phi$ satisfies \eqref{phisym} and \eqref{phisym2}. Let
$$\mathcal B:=\{\phi\in\mathbf Y:\|\phi\|_*\le2C_0\|\mathcal E\|_{**}\}.$$
By Proposition \ref{errnorm}, for $\phi\in\mathcal B$ we have
$$k\mu^\frac14\|\phi\|_*\le Ck\mu^{\frac14+\min\left\{\frac{2N-5}4,\frac{2N-1}8\right\}},$$
which tends to $0$; hence, by Lemma \ref{nonlinest}, for $\phi,\phi_1,\phi_2\in\mathcal B$,
\begin{eqnarray*}
\|\mathcal A(\phi)\|_*&\le&C_0\|\mathcal E\|_{**}+C_0\|\mathcal N(\phi)\|_{**}\le C_0\|\mathcal E\|_{**}+o(1)\|\phi\|_*\le2C_0\|\mathcal E\|_{**},\\
\|\mathcal A(\phi_1)-\mathcal A(\phi_2)\|_*&\le&o(1)\|\phi_1-\phi_2\|_*\le\frac12\|\phi_1-\phi_2\|_*
\end{eqnarray*}
for $k$ large, where $o(1)\to0$ as $k\to+\infty$, uniformly in $\mathcal B$. Since $\mathcal B$ is complete with respect to $\|\cdot\|_*$, the contraction mapping theorem gives a unique fixed point, and the estimate on the constants $\mathfrak c$ follows from Proposition \ref{lin}. Finally, the $C^1$ dependence on the parameters follows in a standard way from the implicit function theorem applied to the map
$$(\lambda,\rho,\widetilde\mu,\phi,\mathfrak c)\mapsto\mathcal E+\mathcal L\phi+\mathcal N(\phi)-\sum_m\mathfrak c_mW_m,$$
after composing with a parameter-dependent isomorphism which fixes the orthogonality conditions in $\mathbf Y$ and the weights; the invertibility of the derivative with respect to $(\phi,\mathfrak c)$ is given by Proposition \ref{lin}. We refer to \cite{dmpp11} for the details of this argument in a completely analogous setting.
\end{proof}

\begin{remark}\label{remtau}
The weights $w_*$, $w_{\mathrm{in}}$ and $w_\partial$ correspond to the case $\tau=\frac14$ of the family
$$w_*^\tau(x):=\sum_{j=1}^k\frac{\mu^\tau}{(\mu+|x-\rho\xi_j|)^{\frac{N-2}2+\tau}},\qquad w_{\mathrm{in}}^\tau(x):=\sum_{j=1}^k\frac{\mu^\tau}{(\mu+|x-\rho\xi_j|)^{\frac{N+2}2+\tau}},$$
$$w_\partial^\tau(x):=\sum_{j=1}^k\frac{\mu^\tau}{(\mu+|x-\rho\xi_j|)^{\frac N2+\tau}},\qquad\tau>0.$$
The restriction $\tau<\frac{N-2}2$ is needed to apply Lemma \ref{green} to $w_{\mathrm{in}}^\tau$ and $w_\partial^\tau$. Since $k\sqrt\mu\le C$ in every dimension, for $\tau<\frac12$ we have $k\mu^\tau\to+\infty$, so that $w_*^\tau$ is of order $k\mu^\tau\to+\infty$ at the scale of $U_0$; this is the reason for the normalization of $\mathfrak c_\lambda$ in Proposition \ref{lin} and for the separate treatment of the scale of $U_0$ in Step 2 of its proof. When $N\ge4$ one could also take $\tau=\frac12$: in this case $k\mu^\tau$ is bounded from above and from below, and no normalization is needed. This choice is not available when $N=3$, since then $k\mu^\frac12\to0$ by \eqref{kmuN}. On the other hand, when $N=3$ the value of $\tau$ cannot be too large either, because of the estimate of the remainder in Step 1 of the proof of Proposition \ref{expansion}. The value $\tau=\frac14$ allows us to treat all the dimensions $N\ge3$ at once.
\end{remark}

\section{The reduced problem}\label{secred}

Solutions to \eqref{prob} are critical points of the functional
$$J(u):=\frac12\int_{\mathbb R^N_+}|\nabla u|^2-\frac{(N-2)^2K}{8N(N-1)}\int_{\mathbb R^N_+}|u|^\frac{2N}{N-2}-\frac{(N-2)^2H}{4(N-1)}\int_{\partial\mathbb R^N_+}|u|^\frac{2(N-1)}{N-2},\qquad u\in\mathcal D^{1,2}\left(\mathbb R^N_+\right),$$
and, for smooth decaying functions $u$,
$$J'(u)[v]=-\left\langle\left(\Delta u+c_K|u|^\frac4{N-2}u,\partial_{x_N}u+c_H|u|^\frac2{N-2}u\right),v\right\rangle.$$
Let $\phi=\phi_{\lambda,\rho,\widetilde\mu}$ be given by Proposition \ref{nonlin}, and define the reduced energy
$$F(\lambda,\rho,\widetilde\mu):=J\left(\Upsilon_{\lambda,\rho,\widetilde\mu}+\phi_{\lambda,\rho,\widetilde\mu}\right).$$

\begin{lemma}\label{scaling}
For $s$ close to $1$, $F(s\lambda,s\rho,s\widetilde\mu)=F(\lambda,\rho,\widetilde\mu)$. In particular,
$$\lambda\partial_\lambda F+\rho\partial_\rho F+\widetilde\mu\partial_{\widetilde\mu}F=0.$$
\end{lemma}

\begin{proof}
Since $\mu$ depends linearly on $\widetilde\mu$, we have
$$\Upsilon_{s\lambda,s\rho,s\widetilde\mu}(x)=s^{-\frac{N-2}2}\Upsilon_{\lambda,\rho,\widetilde\mu}\left(\frac xs\right).$$
The weights corresponding to the parameters $(s\lambda,s\rho,s\widetilde\mu)$ satisfy
$$w_*^{(s)}(x)=s^{-\frac{N-2}2}w_*\left(\frac xs\right),\qquad w_{\mathrm{in}}^{(s)}(x)=s^{-\frac{N+2}2}w_{\mathrm{in}}\left(\frac xs\right),\qquad w_\partial^{(s)}(x)=s^{-\frac N2}w_\partial\left(\frac xs\right),$$
so the rescaling $\phi\mapsto s^{-\frac{N-2}2}\phi\left(\frac\cdot s\right)$ is an isometry for $\|\cdot\|_*$ which maps $\mathbf Y_{\lambda,\rho,\widetilde\mu}$ onto $\mathbf Y_{s\lambda,s\rho,s\widetilde\mu}$ and solutions to \eqref{nonlinproj} into solutions to \eqref{nonlinproj}. By the uniqueness in Proposition \ref{nonlin},
$$\phi_{s\lambda,s\rho,s\widetilde\mu}(x)=s^{-\frac{N-2}2}\phi_{\lambda,\rho,\widetilde\mu}\left(\frac xs\right),$$
and the claim follows from the invariance of $J$ under dilations.
\end{proof}

\begin{lemma}\label{critical}
If $k$ is large enough and $(\lambda,\rho,\widetilde\mu)$ is a critical point of $F$, then $\mathfrak c_\lambda=\mathfrak c_\rho=\mathfrak c_\mu=0$; hence, $u=\Upsilon+\phi$ solves \eqref{prob}.
\end{lemma}

\begin{proof}
By \eqref{nonlinproj}, for $l\in\{\lambda,\rho,\widetilde\mu\}$,
$$0=\partial_lF=J'(\Upsilon+\phi)[\partial_l(\Upsilon+\phi)]=-\sum_{m\in\{\lambda,\rho,\mu\}}\mathfrak c_m\langle W_m,\partial_l\Upsilon+\partial_l\phi\rangle.$$
We have
$$\partial_\lambda\Upsilon=\widetilde Z_\lambda,\qquad\partial_\rho\Upsilon=-\sum_j\widetilde Z_{j,\rho},\qquad\partial_{\widetilde\mu}\Upsilon=-\frac\mu{\widetilde\mu}\sum_j\widetilde Z_{j,\mu},$$
and, differentiating the orthogonality conditions $\langle W_m,\phi\rangle=0$, we get $\langle W_m,\partial_l\phi\rangle=-\langle\partial_lW_m,\phi\rangle$. Note that $W_\lambda$ does not depend on $\rho$ and $\widetilde\mu$, and that $W_\rho$, $W_\mu$ do not depend on $\lambda$. Moreover,
$$|\partial_\lambda W_\lambda|\le\frac C{(1+|x|)^{N+2}},$$
$$|\partial_\rho W_m|\le C\sum_{j=1}^k\frac{\mu^\frac N2}{(\mu+r_j)^{N+3}},\qquad|\partial_{\widetilde\mu}W_m|\le C\sum_{j=1}^k\frac{\mu^\frac N2}{(\mu+r_j)^{N+2}}\qquad(m\in\{\rho,\mu\})$$
in $\mathbb R^N_+$, with analogous bounds on $\partial\mathbb R^N_+$, where the exponents are decreased by $2$ and $\mu^\frac N2$ is replaced by $\mu^\frac{N-2}2$. Using $|\phi|\le\|\phi\|_*w_*$, Lemma \ref{weights} and Lemmas \ref{integral} and \ref{tube}, we get
$$|\langle\partial_\lambda W_\lambda,\phi\rangle|\le Ck\mu^\frac14\|\phi\|_*,\qquad|\langle\partial_\rho W_m,\phi\rangle|\le C\frac k{\mu^2}\|\phi\|_*,\qquad|\langle\partial_{\widetilde\mu}W_m,\phi\rangle|\le C\frac k\mu\|\phi\|_*.$$
For instance, the main contribution to the second integral comes from the balls, where
$$w_*\le C\left(\frac{\mu^\frac14}{(\mu+r_j)^\frac{2N-3}4}+k\mu^\frac14\right)$$
by \eqref{wball}, and
$$\int_{B_{\sqrt\mu}(0)}\frac{\mu^\frac N2}{(\mu+|x|)^{N+3}}\frac{\mu^\frac14}{(\mu+|x|)^\frac{2N-3}4}\mathrm dx\le\frac C{\mu^2}.$$
On the other hand, by the computations in the proof of Lemma \ref{c} and by symmetry,
\begin{eqnarray*}
&&\langle W_\lambda,\widetilde Z_\lambda\rangle\ge\frac1C,\qquad\left|\langle W_m,\widetilde Z_\lambda\rangle\right|\le Ck\mu^\frac{N-4}2,\qquad\left|\langle W_\lambda,\textstyle\sum_j\widetilde Z_{j,l}\rangle\right|\le Ck\mu^\frac{N-4}2,\\
&&\left|\langle W_l,\textstyle\sum_j\widetilde Z_{j,l}\rangle\right|=k\left|\langle W_l,\widetilde Z_{1,l}\rangle\right|\ge\frac k{C\mu^2},\qquad\left|\langle W_m,\textstyle\sum_j\widetilde Z_{j,l}\rangle\right|\le Ck\mu^\frac{N-6}2\quad(m\ne l),
\end{eqnarray*}
for $l,m\in\{\rho,\mu\}$. We write
$$\mathfrak c_\lambda=k\mu^\frac14\widehat{\mathfrak c}_\lambda,\qquad\mathfrak c_\rho=\mu\widehat{\mathfrak c}_\rho,\qquad\mathfrak c_\mu=\mu\widehat{\mathfrak c}_\mu,$$
and we divide the equations $\partial_\lambda F=0$, $\partial_\rho F=0$ and $\partial_{\widetilde\mu}F=0$ by $k\mu^\frac14$, $\frac k\mu$ and $k$, respectively. We obtain a linear homogeneous system for $(\widehat{\mathfrak c}_\lambda,\widehat{\mathfrak c}_\rho,\widehat{\mathfrak c}_\mu)$, whose matrix is the sum of a diagonal matrix with entries bounded away from zero and of a matrix whose entries are
$$O\left(\mu^\frac{2N-5}4+k\mu^\frac{2N-3}4+\mu^\frac{N-2}2+\|\phi\|_*+k\mu^\frac14\|\phi\|_*\right).$$
These entries tend to $0$ by \eqref{kmu}, \eqref{kmuN} and Proposition \ref{nonlin}; therefore, the matrix is invertible for $k$ large, and $\mathfrak c_\lambda=\mathfrak c_\rho=\mathfrak c_\mu=0$.
\end{proof}

Let
\begin{eqnarray}
\nonumber\mathfrak E&:=&J(U),\\
\label{A}A&:=&c_K\int_{\mathbb R^N_+}U^\frac{N+2}{N-2}+c_H\int_{\partial\mathbb R^N_+}U^\frac N{N-2}=\frac{(N-2)|\mathbb S^{N-1}|}2\left(2\sqrt{N(N-1)}\right)^\frac{N-2}2,\\
\nonumber\mathfrak B&:=&A\left(2\sqrt{N(N-1)}\right)^\frac{N-2}2.
\end{eqnarray}
The value of $A$ follows from Green's representation formula
$$U(x)=\int_{\mathbb R^N_+}G(x,y)c_KU^\frac{N+2}{N-2}+\int_{\partial\mathbb R^N_+}G(x,y)c_HU^\frac N{N-2},$$
since, as $|x|\to+\infty$,
$$G(x,y)=\frac{2+o(1)}{(N-2)|\mathbb S^{N-1}|}|x|^{2-N},\qquad U(x)=(1+o(1))\left(2\sqrt{N(N-1)}\right)^\frac{N-2}2|x|^{2-N}.$$

\begin{proposition}\label{expansion}
Uniformly for $(\lambda,\rho,\widetilde\mu)$ in compact subsets of $(0,+\infty)^3$,
$$F(\lambda,\rho,\widetilde\mu)=(k+1)\mathfrak E+\mathfrak B\frac k{S_k}\left({\Psi}(\lambda,\rho,\widetilde\mu)+o(1)\right),$$
where
$${\Psi}(\lambda,\rho,\widetilde\mu):=\widetilde\mu^\frac{N-2}2\left(\frac\lambda{\kappa\lambda^2+\rho^2}\right)^\frac{N-2}2-\frac12\left(\frac{\widetilde\mu}\rho\right)^{N-2}$$
and
$$\frac k{S_k}=\frac{k\mu^\frac{N-2}2}{\widetilde\mu^\frac{N-2}2},\qquad\mbox{which is of order }k^{3-N}\mbox{ if }N\ge4\mbox{ and equals }\frac{\pi+o(1)}{\log k}\mbox{ if }N=3.$$
\end{proposition}

\begin{proof}
Throughout the proof, $r_j=|x-\rho\xi_j|$, and all the remainders have to be shown to be $o\left(k\mu^\frac{N-2}2\right)=o\left(\frac k{S_k}\right)$. Recall that, by Proposition \ref{nonlin},
$$\|\phi\|_*\le C\mu^{\min\left\{\frac{2N-5}4,\frac{2N-1}8\right\}},\qquad\qquad k\mu^\frac14\|\phi\|_*\to0.$$
The proof consists of two steps.\\
{\bf \emph{Step 1: $J(\Upsilon+\phi)-J(\Upsilon)=o\left(k\mu^\frac{N-2}2\right)$.}} Since $\langle W_m,\phi\rangle=0$, by \eqref{nonlinproj} we have $\langle\mathcal L\phi,\phi\rangle=-\langle\mathcal E+\mathcal N(\phi),\phi\rangle$; hence, {integrating the identity $\frac{\mathrm d}{\mathrm ds}J(\Upsilon+s\phi)=-\langle\mathcal E+s\mathcal L\phi+\mathcal N(s\phi),\phi\rangle$ over $s\in[0,1]$, we get}
$$J(\Upsilon+\phi)-J(\Upsilon)=-\langle\mathcal E,\phi\rangle-\frac12\langle\mathcal L\phi,\phi\rangle{-\int_0^1\langle\mathcal N(s\phi),\phi\rangle\,\mathrm ds}=-\frac12\langle\mathcal E,\phi\rangle+{O\left(\sup_{s\in[0,1]}\langle|\mathcal N(s\phi)|,|\phi|\rangle\right)}.$$

We use $|\phi|\le\|\phi\|_*w_*$, \eqref{errpoint} and Lemma \ref{weights}. In the balls, by \eqref{wball}, \eqref{integral3} and \eqref{integral4},
$$\int_{B_{\sqrt\mu}(\rho\xi_j)}|\mathcal E_{\mathrm{in}}|w_*+\int_{\partial\mathbb R^N_+\cap B_{\sqrt\mu}(\rho\xi_j)}|\mathcal E_\partial|w_*\le C\left(\mu^{\min\left\{\frac{N-2}2,\frac{2N+1}8\right\}}+k\mu^\frac{2N-1}4\log\frac1\mu\right).$$
In $D$, if $N\ge4$, by \eqref{wball}, \eqref{sD} and \eqref{tube1} (with $a=\frac{6N-19}4$),
\begin{eqnarray*}
&&\int_D|\mathcal E_{\mathrm{in}}|w_*+\int_{D\cap\partial\mathbb R^N_+}|\mathcal E_\partial|w_*\\
&\le&Ck\mu^\frac14\left(\int_{B_{2\rho}(0)}\frac{\mu^\frac{N-3}2\,\mathrm dx}{(\delta+\sqrt\mu)^\frac{6N-19}4}+\int_{\partial\mathbb R^N_+\cap B_{2\rho}(0)}\frac{\mu^\frac{N-3}2\,\mathrm dx}{(\delta+\sqrt\mu)^\frac{6N-19}4}+\mu^\frac{N-3}2\right)\\
&\le&Ck\mu^\frac14\mu^{\min\left\{\frac{N-3}2,\frac{2N-1}8\right\}},
\end{eqnarray*}
while, if $N=3$, the same integrals are bounded by $Ck\mu^\frac14\cdot k\mu^\frac12$, by \eqref{wball} and since
$$\int_{B_{2\rho}(0)}U_i+\int_{\partial\mathbb R^3_+\cap B_{2\rho}(0)}U_i\le C\mu^\frac12.$$
Therefore, $|\langle\mathcal E,\phi\rangle|=o\left(k\mu^\frac{N-2}2\right)$. Indeed, the contribution of the balls, divided by $k\mu^\frac{N-2}2$, is bounded by
$$C\|\phi\|_*\left(\mu^{\min\left\{0,{\frac{9-2N}8}\right\}}+k\mu^\frac34\log\frac1\mu\right)\to0,$$
while the contribution of $D$, divided by $k\mu^\frac{N-2}2$, is bounded by $Ck\mu^\frac12$ if $N=3$, by $C\mu^\frac12$ if $N=4$, by $C\mu^\frac78$ if $N=5$ and by $C\mu$ if $N\ge6$.

As for the nonlinear term, we have
$$\langle|\mathcal N({s}\phi)|,|\phi|\rangle\le\|\mathcal N({s}\phi)\|_{**}\|\phi\|_*\langle w_{\mathrm{in}}+w_\partial,w_*\rangle{,\qquad s\in[0,1].}$$
We claim that
\begin{equation}\label{winwstar}
\langle w_{\mathrm{in}}+w_\partial,w_*\rangle\le C\left(k+k^2\mu^\frac12\right).
\end{equation}
Indeed, by symmetry,
$$\langle w_{\mathrm{in}},w_*\rangle=k\sum_{l=1}^k\int_{\mathbb R^N_+}\frac{\mu^\frac12\,\mathrm dx}{(\mu+r_1)^\frac{2N+5}4(\mu+r_l)^\frac{2N-3}4}.$$
By Lemma \ref{twopoints} (with $n=N$, $p=\frac{2N+5}4$ and $q=\frac{2N-3}4$, so that $p+q=N+\frac12$), the $l$-th integral is bounded by $C\mu^\frac12(\mu+\rho|\xi_1-\xi_l|)^{-\frac12}$, that is, by $C$ if $l=1$ and by $C\mu^\frac12|\xi_1-\xi_l|^{-\frac12}$ if $l\ne1$. Since $\sum_{l\ge2}|\xi_1-\xi_l|^{-\frac12}\le Ck$ by Lemma \ref{sum}, we get $\langle w_{\mathrm{in}},w_*\rangle\le Ck\left(1+k\mu^\frac12\right)$. The same argument works on $\partial\mathbb R^N_+$, with $n=N-1$, $p=\frac{2N+1}4$, $q=\frac{2N-3}4$ and $p+q=N-\frac12$. This proves \eqref{winwstar}. By Lemma \ref{nonlinest}{, applied to $s\phi$},
$${\sup_{s\in[0,1]}}\langle|\mathcal N({s}\phi)|,|\phi|\rangle\le C\left(k\mu^\frac14\|\phi\|_*\right)^{\min\left\{1,\frac2{N-2}\right\}}\|\phi\|_*^2\left(k+k^2\mu^\frac12\right),$$
and the right-hand side, divided by $k\mu^\frac{N-2}2$, is bounded by $Ck\mu^\frac12\left(1+k\mu^\frac12\right)$ if $N=3$, by $Ck\mu^\frac32$ if $N=4$, and by $C\mu^\frac34$ if $N\ge5$, because
$$2\min\left\{\frac{2N-5}4,\frac{2N-1}8\right\}-\frac{N-2}2=\frac34\qquad\mbox{for }N\ge5;$$
in all cases, it tends to $0$.
{\bf \emph{Step 2: expansion of $J(\Upsilon)$.}} For $i,l\in\{0,\dots,k\}$, $i\ne l$, we set
$$I(U_i,U_l):=\int_{\mathbb R^N_+}\nabla U_i\cdot\nabla U_l=c_K\int_{\mathbb R^N_+}U_i^\frac{N+2}{N-2}U_l+c_H\int_{\partial\mathbb R^N_+}U_i^\frac N{N-2}U_l,$$
where the second identity holds because $U_i$ solves \eqref{prob}. Let $a_0:=U_0$ and $a_j:=-U_j$ for $j\ge1$, so that $\Upsilon=\sum_ia_i$, and let
$$F_t(\sigma):=\frac{|\sigma|^{t+1}}{t+1},\qquad\qquad f_t(\sigma):=F_t'(\sigma)=|\sigma|^{t-1}\sigma.$$
For real numbers $a_0,\dots,a_k$, let $M:=|a_{i_*}|=\max_i|a_i|$ and $S':=\sum_{i\ne i_*}|a_i|$. A Taylor expansion of $F_t$ around $a_{i_*}$ gives, for $t>1$,
\begin{equation}\label{elemexp}
\Big|F_t\Big(\sum_ia_i\Big)-\sum_iF_t(a_i)-\sum_{i\ne l}f_t(a_i)a_l\Big|\le C\left(M^{t-1}S'^2+MS'^t+S'^{t+1}\right).
\end{equation}
Since
$$c_K\int_{\mathbb R^N_+}\sum_{i\ne l}|a_i|^\frac4{N-2}a_ia_l+c_H\int_{\partial\mathbb R^N_+}\sum_{i\ne l}|a_i|^\frac2{N-2}a_ia_l=2\sum_{i<l}\pm I(U_i,U_l),$$
with the sign $+$ if $i,l\ge1$ and $-$ if $i=0$, and since $J(U_i)=\mathfrak E$ for all $i$ by the invariance of $J$, we obtain
$$J(\Upsilon)=(k+1)\mathfrak E+\sum_{j=1}^kI(U_0,U_j)-\sum_{1\le i<j\le k}I(U_i,U_j)+R,$$
where $|R|$ is bounded by the integrals of the right-hand sides of \eqref{elemexp}, with $t=\frac{N+2}{N-2}$ in $\mathbb R^N_+$ and $t=\frac N{N-2}$ on $\partial\mathbb R^N_+$.

In $B_{\sqrt\mu}(\rho\xi_j)$, all the $|a_i|$ with $i\ne j$ add up to at most $C$, by \eqref{sumu}, so that the right-hand side of \eqref{elemexp} is bounded by $C\left(U_j^{t-1}+U_j+1\right)$. By \eqref{integral3} and \eqref{integral4}, the contribution of each ball is $O\left(\mu^\frac{N-1}2\log\frac1\mu\right)$, and the total contribution of the balls is
$$O\left(k\mu^\frac{N-1}2\log\frac1\mu\right)=o\left(k\mu^\frac{N-2}2\right).$$
In $D$ we expand around $U_0$ instead: since $U_0\ge\frac1C(1+|x|)^{2-N}$ and $\sum_{j=1}^kU_j\le C(1+|x|)^{2-N}$ by \eqref{sumu}, the same argument gives
$$|R_D|\le C\int_D\left(\frac1{(1+|x|)^4}\Big(\sum_{j=1}^kU_j\Big)^2+\Big(\sum_{j=1}^kU_j\Big)^\frac{2N}{N-2}+\frac1{(1+|x|)^{N-2}}\sum_{j=1}^kU_j^\frac{N+2}{N-2}\right)$$
$$+C\int_{D\cap\partial\mathbb R^N_+}\left(\frac1{(1+|x|)^2}\Big(\sum_{j=1}^kU_j\Big)^2+\Big(\sum_{j=1}^kU_j\Big)^\frac{2(N-1)}{N-2}+\frac1{(1+|x|)^{N-2}}\sum_{j=1}^kU_j^\frac N{N-2}\right).$$
If $N\ge4$, by \eqref{sD}, \eqref{comparout} (with $\theta=\frac{N+2}2$, $\alpha=N+2$ and with $\theta=\frac N2$, $\alpha=N$) and \eqref{tube1}, every term is
$$O\left(\mu^\frac{N-3}2\sqrt\mu\log\frac1\mu\right)=o\left(k\mu^\frac{N-2}2\right);$$
for instance,
$$\int_{B_{2\rho}(0)}\Big(\sum_{j=1}^kU_j\Big)^2\le C\mu^{N-3}\int_{B_{2\rho}(0)}(\delta+\sqrt\mu)^{6-2N}\le C\mu^{N-3}\left(1+\mu^\frac{5-N}2\right)\log\frac1\mu,$$
$$\int_{\partial\mathbb R^N_+\cap B_{2\rho}(0)}\Big(\sum_{j=1}^kU_j\Big)^2\le C\mu^{N-3}\left(1+\mu^\frac{4-N}2\right)\log\frac1\mu.$$
If $N=3$, since $\sum_jU_j\le\frac C{1+|x|}$ in $D$, all the terms are bounded by those involving $\left(\sum_jU_j\right)^2$. By \eqref{sumu3} and since $\log\frac1\delta$ is square integrable near $\Gamma$, both in $\mathbb R^3$ and in the plane $\partial\mathbb R^3_+$, we get
$$|R_D|\le C\left(k\mu\log\frac1\mu+k^2\mu\right)=o\left(k\mu^\frac12\right),$$
by \eqref{kmuN}.

Next,
$$\int_{\mathbb R^N_+}U_j^\frac{N+2}{N-2}=\mu^\frac{N-2}2\int_{\mathbb R^N_+}U^\frac{N+2}{N-2},\qquad\int_{\partial\mathbb R^N_+}U_j^\frac N{N-2}=\mu^\frac{N-2}2\int_{\partial\mathbb R^N_+}U^\frac N{N-2}.$$
Since $|U_0(x)-U_0(\rho\xi_j)|\le C\min\{1,r_j\}$, we have
$$\left|I(U_0,U_j)-A\mu^\frac{N-2}2U_0(\rho\xi_j)\right|\le C\int_{\mathbb R^N_+}U_j^\frac{N+2}{N-2}r_j+C\int_{\partial\mathbb R^N_+}U_j^\frac N{N-2}r_j\le C\mu^\frac N2\log\frac1\mu,$$
and
$$A\mu^\frac{N-2}2U_0(\rho\xi_j)=\mathfrak B\mu^\frac{N-2}2\left(\frac\lambda{\kappa\lambda^2+\rho^2}\right)^\frac{N-2}2,$$
where we used the identity
$$K\lambda^2+|\rho\xi_j-\lambda x_0|^2=K\lambda^2+\rho^2+N(N-1)H^2\lambda^2=\kappa\lambda^2+\rho^2.$$
Similarly, for $i\ne j$, $i,j\ge1$, we set $t_{ij}:=\frac\rho2|\xi_i-\xi_j|\ge\frac1{Ck}\ge\frac{\sqrt\mu}C$. Since
$$U_i(\rho\xi_j)=\left(1+O\left(\frac\mu{|\xi_i-\xi_j|}\right)\right)\frac{\left(2\sqrt{N(N-1)}\,\mu\right)^\frac{N-2}2}{\rho^{N-2}|\xi_i-\xi_j|^{N-2}},\qquad|\nabla U_i|\le C\frac{\mu^\frac{N-2}2}{t_{ij}^{N-1}}\quad\mbox{in }B_{t_{ij}}(\rho\xi_j),$$
and
$$\int_{\{r_j>t_{ij}\}}U_j^\frac{N+2}{N-2}\left(U_i+U_i(\rho\xi_j)\right)\le C\frac{\mu^\frac{N+2}2}{t_{ij}^2}\cdot\frac{\mu^\frac{N-2}2}{t_{ij}^{N-2}}$$
(and similarly on the boundary), we get
$$I(U_i,U_j)=\mathfrak B\frac{\mu^{N-2}}{\rho^{N-2}|\xi_i-\xi_j|^{N-2}}\left(1+O\left(\frac\mu{|\xi_i-\xi_j|}\log\frac1\mu\right)\right).$$
By Lemma \ref{sum} we have $\sum_{j\ge2}|\xi_1-\xi_j|^{1-N}\le Ck^{N-1}\le CkS_k$, so that the relative error in the sum is $O\left(k\mu\log\frac1\mu\right)=O\left(\sqrt\mu\log\frac1\mu\right)$. Summing and using the symmetry of the configuration, we obtain
$$\sum_{1\le i<j\le k}I(U_i,U_j)=\frac k2\sum_{j=2}^kI(U_1,U_j)=\frac k2\mathfrak B\frac{\mu^{N-2}}{\rho^{N-2}}S_k\left(1+O\left(\sqrt\mu\log\frac1\mu\right)\right).$$
Finally, $\mu^\frac{N-2}2=\frac{\widetilde\mu^{(N-2)/2}}{S_k}$ and $\mu^{N-2}S_k=\frac{\widetilde\mu^{N-2}}{S_k}$, and the remainders
$$O\left(k\mu^\frac N2\log\frac1\mu\right),\qquad O\left(k\mu^{N-2}S_k\sqrt\mu\log\frac1\mu\right)$$
are $o\left(\frac k{S_k}\right)$.
\\
The two steps give the claim.
\end{proof}

\begin{proof}[Proof of Theorem \ref{main}]
We have
$${\Psi}(\lambda,1,\widetilde\mu)=t\,{\omega}(\lambda)-\frac{t^2}2,\qquad\mbox{where}\quad t:=\widetilde\mu^\frac{N-2}2\quad\mbox{and}\quad {\omega}(\lambda):=\left(\frac\lambda{\kappa\lambda^2+1}\right)^\frac{N-2}2.$$
The function ${\omega}$ has a unique critical point in $(0,+\infty)$, which is a strict nondegenerate maximum at $\lambda_0=\frac1{\sqrt\kappa}$, with ${\omega}(\lambda_0)=(2\sqrt\kappa)^{-\frac{N-2}2}$. Hence, the function $(\lambda,t)\mapsto t{\omega}(\lambda)-\frac{t^2}2$ has a nondegenerate strict local maximum at $(\lambda_0,{\omega}(\lambda_0))$, where its Hessian is $\mathrm{diag}(t\,{\omega}''(\lambda_0),-1)$; equivalently, ${\Psi}(\cdot,1,\cdot)$ has a nondegenerate strict local maximum at
$$(\lambda_0,\widetilde\mu_0)=\left(\frac1{\sqrt\kappa},\frac1{2\sqrt\kappa}\right).$$
Let $B$ be a small closed ball centered at $(\lambda_0,\widetilde\mu_0)$ such that
$$\max_{\partial B}{\Psi}(\cdot,1,\cdot)<{\Psi}(\lambda_0,1,\widetilde\mu_0)-\varepsilon_0$$
for some $\varepsilon_0>0$. By Proposition \ref{expansion}, for $k$ large the function $(\lambda,\widetilde\mu)\mapsto F(\lambda,1,\widetilde\mu)$ attains its maximum on $B$ at an interior point $(\lambda_k,\widetilde\mu_k)$, and $(\lambda_k,\widetilde\mu_k)\to(\lambda_0,\widetilde\mu_0)$, since $B$ can be taken arbitrarily small. Since $F$ is of class $C^1$, we have $\partial_\lambda F=\partial_{\widetilde\mu}F=0$ at $(\lambda_k,1,\widetilde\mu_k)$, and Lemma \ref{scaling} gives $\partial_\rho F=0$ as well. By Lemma \ref{critical}, $u_k:=\Upsilon+\phi$ solves \eqref{prob} with $\rho=1$.

By \eqref{mutilde},
$$\mu_k=\frac{\widetilde\mu_k}{S_k^\frac2{N-2}}=\frac{\mathfrak a_N+o(1)}{k^2},\qquad\mathfrak a_N=\frac{\widetilde\mu_0}{\mathfrak c_{(N-2)}^\frac2{N-2}},\qquad\mbox{if }N\ge4,$$
$$\mu_k=\frac{\pi^2\widetilde\mu_k(1+o(1))}{k^2\log^2k}=\frac{\mathfrak a_3+o(1)}{k^2\log^2k},\qquad\mathfrak a_3=\pi^2\widetilde\mu_0=\frac{\pi^2}{2\sqrt\kappa},\qquad\mbox{if }N=3.$$
Moreover, since $w_*(0)\le Ck\mu_k^\frac14$ and $\sum_jU_j(0)\le Ck\mu_k^\frac{N-2}2$, Proposition \ref{nonlin} gives
$$u_k(0)=U_0(0)+O\left(k\mu_k^\frac{N-2}2\right)+O\left(k\mu_k^\frac14\|\phi_k\|_*\right)>0$$
for $k$ large, while
$$u_k(\xi_1)\le-\frac1C\mu_k^{-\frac{N-2}2}+C+\|\phi_k\|_*w_*(\xi_1)\le-\frac1{2C}\mu_k^{-\frac{N-2}2},$$
since $w_*(\xi_1)\le C\left(\mu_k^{-\frac{N-2}2}+k\mu_k^\frac14\right)$ by \eqref{wball}, $\|\phi_k\|_*\to0$ and $k\mu_k^\frac14\|\phi_k\|_*\to0$. Thus, $u_k$ changes sign and $\|u_k\|_{L^\infty(\mathbb R^N_+)}\to+\infty$; in particular, infinitely many of the functions $u_k$ are distinct.
\end{proof}

\appendix

\section{Basic estimates}

\begin{lemma}\label{sum}
For any $\alpha>0$ there exists $c=c_\alpha>0$ such that
$$\sum_{j=2}^k\frac1{|\xi_1-\xi_j|^\alpha}=c(1+o(1))\cdot\left\{\begin{array}{ll}k&\alpha<1,\\k\log k&\alpha=1,\\k^\alpha&\alpha>1,\end{array}\right.\qquad c=\left\{\begin{array}{ll}\frac1{2^\alpha}\int_0^1\frac{\mathrm dt}{\sin^\alpha(\pi t)}&\alpha<1,\\\frac1\pi&\alpha=1,\\\mathfrak c_{(\alpha)}=\frac{\zeta(\alpha)}{2^{\alpha-1}\pi^\alpha}&\alpha>1.\end{array}\right.$$
\end{lemma}

\begin{proof}
Since $|\xi_1-\xi_j|=2\sin\frac{\pi(j-1)}k$,
$$\sum_{j=2}^k\frac1{|\xi_1-\xi_j|^\alpha}=\frac1{2^\alpha}\sum_{m=1}^{k-1}\frac1{\sin^\alpha\frac{\pi m}k}.$$
If $\alpha<1$, then $\frac1k\sum_{m=1}^{k-1}f\left(\frac mk\right)$, with
$$f(t)=\frac1{2^\alpha\sin^\alpha(\pi t)}\in L^1(0,1),$$
which is convex near $0$ and $1$ and monotone near the endpoints, is a Riemann sum converging to $\int_0^1f$. If $\alpha\ge1$, by symmetry and since $\sin s=s(1+O(s^2))$,
\begin{eqnarray*}
\sum_{m=1}^{k-1}\frac1{\sin^\alpha\frac{\pi m}k}&=&2\sum_{m=1}^{\lfloor\frac{k-1}2\rfloor}\frac1{\sin^\alpha\frac{\pi m}k}+O(1)=\frac{2k^\alpha}{\pi^\alpha}\sum_{m=1}^{\lfloor\frac{k-1}2\rfloor}\frac1{m^\alpha}\left(1+O\left(\frac{m^2}{k^2}\right)\right)+O(1)\\
&=&\frac{2k^\alpha}{\pi^\alpha}\sum_{m=1}^{\lfloor\frac{k-1}2\rfloor}\frac1{m^\alpha}+O(g(k)),\qquad g(k)=\left\{\begin{array}{ll}k&\alpha<3,\\k\log k&\alpha=3,\\k^{\alpha-2}&\alpha>3.\end{array}\right.
\end{eqnarray*}
If $\alpha>1$ the sum converges to $\zeta(\alpha)$, while if $\alpha=1$ it equals $\log k+O(1)$. In both cases $g(k)$ is negligible with respect to the main term, and dividing by $2^\alpha$ we get the claim.
\end{proof}

\begin{lemma}\label{abp}
For any $p>0$ there exists $C_p>0$ such that
$$\left||a-b|^p-a^p\right|\le C_pb\max\{a,b\}^{p-1}\qquad\forall a,b\ge0,\ \max\{a,b\}>0.$$
\end{lemma}

\begin{proof}
If $a=0$, the claim is trivial. Otherwise, by homogeneity we may assume $a=1$. If $b\le\frac12$, the mean value theorem gives $\left||1-b|^p-1\right|\le p\max\{1,2^{1-p}\}b$. If $b\ge\frac12$, then $\left||1-b|^p-1\right|\le2\max\{1,b\}^p\le4b\max\{1,b\}^{p-1}$.
\end{proof}

\begin{lemma}\label{equivnorm}
For any $K,H$ satisfying \eqref{condhk} there exists $C>0$, depending only on $N$, $K$ and $H$, such that, for any $x\in\overline{\mathbb R^N_+}$,
$$\frac1C\le\frac{K+|x-x_0|^2}{1+|x|^2}\le C,$$
where $x_0$ is as in \eqref{bubble}.
\end{lemma}

\begin{proof}
Since
$$\left|K+|x-x_0|^2-|x|^2\right|\le2|x_0||x|+|K|+|x_0|^2,$$
we have $\frac{K+|x-x_0|^2}{1+|x|^2}\to1$ as $|x|\to+\infty$, so that the ratio lies between $\frac12$ and $\frac32$ if $|x|>R$, for some $R\gg1$. If $|x|\le R$, the numerator and the denominator are continuous and the denominator is at least $1$, so the ratio is bounded from above. Moreover, for $x\in\overline{\mathbb R^N_+}$,
$$K+|x-x_0|^2\ge K+\left(x_N+\sqrt{N(N-1)}H\right)^2\ge K+N(N-1)\max\{H,0\}^2>0,$$
because $x_N\ge0$; this gives the uniform lower bound.
\end{proof}

\begin{lemma}\label{comparbubble}
Let $N\ge4$, so that $\frac1C\le k\sqrt\mu\le C$ by \eqref{kmu} and \eqref{kmuN}, and let $\theta>0$, $\alpha>1$. There exists $C=C_{\theta,\alpha}>0$ such that, for any $j=1,\dots,k$,
\begin{eqnarray}
\label{comparin}\begin{array}{r}x\in B_{\sqrt\mu}(\rho\xi_j)\cap\Omega_j,\\\theta\le\frac\alpha2\end{array}&\Rightarrow&\frac1{(1+|x|)^\alpha}+\sum_{i=1}^k\frac{\mu^\theta}{(\mu+|x-\rho\xi_i|)^\alpha}\le C\frac{\mu^\theta}{(\mu+|x-\rho\xi_j|)^\alpha};\\
\label{comparout}x\in D&\Rightarrow&\sum_{i=1}^k\frac{\mu^\theta}{(\mu+|x-\rho\xi_i|)^\alpha}\le Ck\mu^\theta\left(\frac1{(1+|x|)^\alpha}+\frac{\chi_{B_{2\rho}(0)}(x)}{(\delta(x)+\sqrt\mu)^{\alpha-1}}\right);\\
\label{comparlow}x\in B_{2\rho}(0)&\Rightarrow&\sum_{i=1}^k\frac{\mu^\theta}{(\mu+|x-\rho\xi_i|)^\alpha}\ge\frac{k\mu^\theta}{C\,(\delta(x)+\sqrt\mu)^{\alpha-1}},
\end{eqnarray}
where $D$ and $\delta$ are defined in Section \ref{sec2}. If moreover $k\mu^\theta\ge\frac1C$ (for instance, if $\theta=\frac14$, by \eqref{kmuquarter}), then
\begin{equation}\label{lowerbound}
\sum_{i=1}^k\frac{\mu^\theta}{(\mu+|x-\rho\xi_i|)^\alpha}\ge\frac1{C(1+|x|)^\alpha}\qquad\forall x\in\overline{\mathbb R^N_+}.
\end{equation}
Furthermore, there exists $C>0$ such that
\begin{eqnarray}
\label{sD}&&\sum_{i=1}^kU_i(x)\le C\left(\frac{\sqrt\mu}{\delta(x)+\sqrt\mu}\right)^{N-3}\quad\forall x\in D\cap B_{2\rho}(0),\\
\nonumber&&\sum_{i=1}^kU_i(x)\le\frac{C\mu^\frac{N-3}2}{(1+|x|)^{N-2}}\quad\forall x\notin B_{2\rho}(0).
\end{eqnarray}
\end{lemma}

\begin{proof}
If $x\in B_{\sqrt\mu}(\rho\xi_j)\cap\Omega_j$, then $\frac1{(1+|x|)^\alpha}\le1$. Moreover, for $i\ne j$ we have $|x-\rho\xi_i|\ge\frac\rho2|\xi_j-\xi_i|$, because $x\in\Omega_j$; hence, by Lemma \ref{sum} and since $k\le C\mu^{-\frac12}$,
$$\sum_{i\ne j}\frac{\mu^\theta}{(\mu+|x-\rho\xi_i|)^\alpha}\le C\mu^\theta\sum_{i\ne j}\frac1{|\xi_j-\xi_i|^\alpha}\le C\mu^\theta k^\alpha\le C\frac{\mu^\theta}{(\sqrt\mu)^\alpha}\le C\frac{\mu^\theta}{(\mu+|x-\rho\xi_j|)^\alpha}.$$
Since also $1\le C\frac{\mu^\theta}{(2\sqrt\mu)^\alpha}$ (as $\theta\le\frac\alpha2$), \eqref{comparin} follows.

If $|x|\ge2\rho$, then $|x-\rho\xi_i|\ge\frac{|x|}2$ for all $i$, and the sum is bounded by $Ck\mu^\theta(1+|x|)^{-\alpha}$. Let now $|x|<2\rho$, and let $\hat x\in\Gamma$ be such that $|x-\hat x|=\delta(x)$. For every $i$ we have $|x-\rho\xi_i|\ge\delta(x)$ and $|x-\rho\xi_i|\ge|\hat x-\rho\xi_i|-\delta(x)$, hence
$$|x-\rho\xi_i|\ge\frac14\left(2\delta(x)+|\hat x-\rho\xi_i|\right).$$
If moreover $x\in D$, then $|x-\rho\xi_i|\ge\sqrt\mu$, so that
$$|x-\rho\xi_i|\ge\frac18\left((\delta(x)+\sqrt\mu)+|\hat x-\rho\xi_i|\right).$$
Since the points $\rho\xi_i$ are equally spaced on $\Gamma$, at mutual distance at least $\frac ck$, for any $m\in\mathbb N$ at most two of them satisfy $\frac{c(m-1)}k\le|\hat x-\rho\xi_i|<\frac{cm}k$; therefore,
$$\sum_{i=1}^k\frac1{|x-\rho\xi_i|^\alpha}\le C\sum_{m=0}^{+\infty}\frac1{\left((\delta(x)+\sqrt\mu)+\frac{cm}k\right)^\alpha}\le\frac C{(\delta(x)+\sqrt\mu)^\alpha}+Ck\int_0^{+\infty}\frac{\mathrm dt}{((\delta(x)+\sqrt\mu)+t)^\alpha}$$
$$\le\frac C{(\delta(x)+\sqrt\mu)^\alpha}+\frac{Ck}{(\delta(x)+\sqrt\mu)^{\alpha-1}}\le\frac{Ck}{(\delta(x)+\sqrt\mu)^{\alpha-1}},$$
because $\delta(x)+\sqrt\mu\ge\sqrt\mu\ge\frac1{Ck}$. This proves \eqref{comparout}.

To prove \eqref{comparlow}, let $x\in B_{2\rho}(0)$. If $\delta(x)+\sqrt\mu\ge\frac\rho2$, all the terms of the sum are bounded from below by $\frac{\mu^\theta}C$ and $\delta(x)+\sqrt\mu\le C$, so the claim follows. If $\delta(x)+\sqrt\mu<\frac\rho2$, the arc of $\Gamma$ centered at $\hat x$ with length $2\min\{{C_1}(\delta(x)+\sqrt\mu),\pi\rho\}$ contains at least $\frac{k(\delta(x)+\sqrt\mu)}C$ points $\rho\xi_i$, provided ${C_1}$ is large enough (here we use again $k(\delta(x)+\sqrt\mu)\ge k\sqrt\mu\ge\frac1C$). For each of these points we have $\mu+|x-\rho\xi_i|\le({C_1}+2)(\delta(x)+\sqrt\mu)$, whence the sum is at least
$$\frac{k(\delta(x)+\sqrt\mu)}C\cdot\frac{\mu^\theta}{(\delta(x)+\sqrt\mu)^\alpha}.$$
Estimate \eqref{lowerbound} follows from $\mu+|x-\rho\xi_i|\le C(1+|x|)$ and $k\mu^\theta\ge\frac1C$. Finally, \eqref{sD} follows from \eqref{ujsize} and from \eqref{comparout} with $\theta=\frac{N-2}2$ and $\alpha=N-2>1$, since $k\mu^\frac{N-2}2\le C\mu^\frac{N-3}2$ and $\delta+\sqrt\mu\le C$ in $B_{2\rho}(0)$.
\end{proof}

\begin{lemma}\label{tube}
Let $N\ge3$. There exists $C>0$ such that, for any $a\ge0$,
\begin{equation}\label{tube1}
\begin{gathered}
\int_{\mathbb R^N_+\cap B_{3\rho}(0)}\frac{\mathrm dy}{(\delta(y)+\sqrt\mu)^a}\le C\cdot\left\{\begin{array}{ll}1&a<N-1,\\\log\frac1\mu&a=N-1,\\\mu^\frac{N-1-a}2&a>N-1,\end{array}\right.\\
\int_{\partial\mathbb R^N_+\cap B_{3\rho}(0)}\frac{\mathrm dy}{(\delta(y)+\sqrt\mu)^a}\le C\cdot\left\{\begin{array}{ll}1&a<N-2,\\\log\frac1\mu&a=N-2,\\\mu^\frac{N-2-a}2&a>N-2.\end{array}\right.
\end{gathered}
\end{equation}
Moreover, if $0<a<N-1$ and $0<\gamma<\min\{2,a\}$, then for any $x\in\overline{\mathbb R^N_+}\cap B_{6\rho}(0)$
\begin{equation}\label{tube2}
\int_{\mathbb R^N_+\cap B_{3\rho}(0)}\frac1{|x-y|^{N-2}}\frac{\mathrm dy}{(\delta(y)+\sqrt\mu)^a}\le\frac C{(\delta(x)+\sqrt\mu)^{a-\gamma}},
\end{equation}
and, if $0<a<N-2$ and $0<\gamma<\min\{1,a\}$,
\begin{equation}\label{tube3}
\int_{\partial\mathbb R^N_+\cap B_{3\rho}(0)}\frac1{|x-y|^{N-2}}\frac{\mathrm dy}{(\delta(y)+\sqrt\mu)^a}\le\frac C{(\delta(x)+\sqrt\mu)^{a-\gamma}}.
\end{equation}
\end{lemma}

\begin{proof}
Since $\Gamma$ is a smooth closed curve of length $2\pi\rho$, for any $z\in\mathbb R^N$, $r>0$ and $t\in(0,r]$ we have
$$\left|\{y\in\mathbb R^N:\,\delta(y)<t\}\cap B_r(z)\right|\le C\,r\,t^{N-1},\qquad\mathcal H^{N-1}\left(\{y\in\partial\mathbb R^N_+:\,\delta(y)<t\}\cap B_r(z)\right)\le C\,r\,t^{N-2}.$$
By the layer-cake formula, \eqref{tube1} follows (the case $a>N-1$ uses $\delta+\sqrt\mu\ge\sqrt\mu$), and we also get
$$\int_{B_r(z)}\frac{\mathrm dy}{(\delta(y)+\sqrt\mu)^a}\le Cr^{N-a}\quad\mbox{if }a<N-1,$$
$$\int_{\partial\mathbb R^N_+\cap B_r(z)}\frac{\mathrm dy}{(\delta(y)+\sqrt\mu)^a}\le Cr^{N-1-a}\quad\mbox{if }a<N-2.$$
To prove \eqref{tube2}, let $\ell:=\delta(x)+\sqrt\mu$. If $|x-y|<\frac\ell2$, then $\delta(y)+\sqrt\mu\ge\delta(x)+\sqrt\mu-|x-y|>\frac\ell2$, so this region contributes at most
$$C\ell^{-a}\int_{|z|<\frac\ell2}|z|^{2-N}\mathrm dz=C\ell^{2-a}.$$
For $m\ge0$, on the shell ${\mathcal A_m}:=\{2^{m-1}\ell\le|x-y|<2^m\ell\}$ we have
$$\int_{{\mathcal A_m}}\frac1{|x-y|^{N-2}}\frac{\mathrm dy}{(\delta(y)+\sqrt\mu)^a}\le\frac C{(2^m\ell)^{N-2}}\int_{B_{2^m\ell}(x)}\frac{\mathrm dy}{(\delta(y)+\sqrt\mu)^a}\le C(2^m\ell)^{2-a}.$$
Summing over the integers $m$ with $2^{m-1}\ell\le9\rho$, we get the bound $C\left(\ell^{2-a}+1+\log\frac1\ell\right)\le C\ell^{\gamma-a}$, because $\ell\le C$ and $\gamma<\min\{2,a\}$. The proof of \eqref{tube3} is the same, using
$$\int_{\partial\mathbb R^N_+\cap\left\{|x-y|<\frac\ell2\right\}}\frac{\mathrm dy}{|x-y|^{N-2}}\le C\ell$$
and the bound $C(2^m\ell)^{1-a}$ on each shell.
\end{proof}

\begin{lemma}\label{integral}
For any $\alpha>0$ there exists $C=C_\alpha>0$ such that
\begin{eqnarray}
\label{integral1}\int_{B_1(0)\setminus B_{\sqrt\mu}(0)}\frac{\mathrm dx}{|x|^\alpha}&\le&C\cdot\left\{\begin{array}{ll}1&\alpha<N,\\\log\frac1\mu&\alpha=N,\\\frac1{\mu^\frac{\alpha-N}2}&\alpha>N;\end{array}\right.\\
\label{integral2}\int_{\partial\mathbb R^N_+\cap B_1(0)\setminus B_{\sqrt\mu}(0)}\frac{\mathrm dx}{|x|^\alpha}&\le&C\cdot\left\{\begin{array}{ll}1&\alpha<N-1,\\\log\frac1\mu&\alpha=N-1,\\\frac1{\mu^\frac{\alpha-N+1}2}&\alpha>N-1;\end{array}\right.\\
\label{integral3}\int_{B_{\sqrt\mu}(0)}\frac{\mathrm dx}{(\mu+|x|)^\alpha}&\le&C\cdot\left\{\begin{array}{ll}\mu^\frac{N-\alpha}2&\alpha<N,\\\log\frac1\mu&\alpha=N,\\\frac1{\mu^{\alpha-N}}&\alpha>N;\end{array}\right.\\
\label{integral4}\int_{\partial\mathbb R^N_+\cap B_{\sqrt\mu}(0)}\frac{\mathrm dx}{(\mu+|x|)^\alpha}&\le&C\cdot\left\{\begin{array}{ll}\mu^\frac{N-1-\alpha}2&\alpha<N-1,\\\log\frac1\mu&\alpha=N-1,\\\frac1{\mu^{\alpha-N+1}}&\alpha>N-1.\end{array}\right.
\end{eqnarray}
\end{lemma}

\begin{proof}
Estimates \eqref{integral1} and \eqref{integral2} follow from a straightforward computation in polar coordinates. To prove \eqref{integral3}, we write, with the change of variables $x=\sqrt\mu y$,
$$\int_{B_{\sqrt\mu}(0)}\frac{\mathrm dx}{(\mu+|x|)^\alpha}\le\int_{B_\mu(0)}\frac{\mathrm dx}{\mu^\alpha}+\int_{B_{\sqrt\mu}(0)\setminus B_\mu(0)}\frac{\mathrm dx}{|x|^\alpha}\le C\mu^{N-\alpha}+\mu^\frac{N-\alpha}2\int_{B_1(0)\setminus B_{\sqrt\mu}(0)}\frac{\mathrm dy}{|y|^\alpha},$$
and then we use \eqref{integral1}. Estimate \eqref{integral4} follows in the same way from \eqref{integral2}.
\end{proof}

\begin{lemma}\label{green}
For any $2<\alpha<N$ and $1<\beta<N-1$ there exist $C=C_\alpha>0$ and $C'=C'_\beta>0$ such that, for any $\mu\in(0,1]$ and $x\in\overline{\mathbb R^N_+}$,
\begin{eqnarray*}
\int_{\mathbb R^N_+}\frac1{|x-y|^{N-2}}\frac{\mathrm dy}{(\mu+|y|)^\alpha}&\le&\frac C{(\mu+|x|)^{\alpha-2}},\\
\int_{\partial\mathbb R^N_+}\frac1{|x-y|^{N-2}}\frac{\mathrm dy}{(\mu+|y|)^\beta}&\le&\frac{C'}{(\mu+|x|)^{\beta-1}}.
\end{eqnarray*}
If instead $\alpha>N$ (respectively, $\beta>N-1$), the right-hand side has to be replaced by
$$\frac{C\mu^{N-\alpha}}{(\mu+|x|)^{N-2}}\qquad\left(\mbox{respectively, }\frac{C'\mu^{N-1-\beta}}{(\mu+|x|)^{N-2}}\right).$$
\end{lemma}

\begin{proof}
We only prove the first estimate for $2<\alpha<N$; the other ones are analogous. Let $R:=\mu+|x|$ and split $\mathbb R^N_+$ into
$${\mathcal A_1}:=\left\{|x-y|<\frac R2\right\},\quad {\mathcal A_2}:=\left\{|x-y|\ge\frac R2,\ \mu+|y|\le2R\right\},\quad {\mathcal A_3}:=\left\{\mu+|y|>2R\right\}.$$
In ${\mathcal A_1}$ we have $\mu+|y|\ge\mu+|x|-|x-y|>\frac R2$, hence
$$\int_{{\mathcal A_1}}\le\left(\frac2R\right)^\alpha\int_{|z|<\frac R2}\frac{\mathrm dz}{|z|^{N-2}}=CR^{2-\alpha}.$$
In ${\mathcal A_2}$, since $\alpha<N$,
$$\int_{{\mathcal A_2}}\le\left(\frac2R\right)^{N-2}\int_{\{|y|\le2R\}}\frac{\mathrm dy}{(\mu+|y|)^\alpha}\le CR^{2-N}R^{N-\alpha}.$$
In ${\mathcal A_3}$ we have $|y|>2|x|+\mu$, hence $|x-y|\ge\frac{|y|}2\ge\frac{\mu+|y|}4$, and, since $\alpha>2$,
$$\int_{{\mathcal A_3}}\le C\int_{\{\mu+|y|>2R\}}\frac{\mathrm dy}{(\mu+|y|)^{N-2+\alpha}}\le CR^{2-\alpha}.$$
\end{proof}

\begin{lemma}\label{twopoints}
Let $n\in\{N-1,N\}$ and $p,q\in(0,n)$ with $p+q>n$. There exists $C>0$ such that, for any $\mu\in(0,1]$ and $a,b\in\mathbb R^n$,
$$\int_{\mathbb R^n}\frac{\mathrm dy}{(\mu+|y-a|)^p(\mu+|y-b|)^q}\le C(\mu+|a-b|)^{n-p-q}.$$
In particular, the same bound holds for the integrals over $\mathbb R^N_+$ (with $n=N$) and over $\partial\mathbb R^N_+\simeq\mathbb R^{N-1}$ (with $n=N-1$).
\end{lemma}

\begin{proof}
Set $d:=\mu+|a-b|$. If $|a-b|\le\mu$, then $\mu+|y-b|\ge\frac12(\mu+|y-a|)$ for all $y$, hence the integral is bounded by
$$2^q\int_{\mathbb R^n}\frac{\mathrm dy}{(\mu+|y-a|)^{p+q}}=C\mu^{n-p-q}\le Cd^{n-p-q},$$
because $p+q>n$ and $\mu\le d\le2\mu$. Assume now that $|a-b|>\mu$, so that $\frac d2\le|a-b|\le d$. In ${\mathcal A_1}:=\left\{|y-a|<\frac{|a-b|}2\right\}$ we have $|y-b|>\frac{|a-b|}2\ge\frac d4$, hence
$$\int_{{\mathcal A_1}}\frac{\mathrm dy}{(\mu+|y-a|)^p(\mu+|y-b|)^q}\le\left(\frac4d\right)^q\int_{\{|z|<d\}}\frac{\mathrm dz}{|z|^p}=Cd^{n-p-q},$$
because $p<n$; the region ${\mathcal A_2}:=\left\{|y-b|<\frac{|a-b|}2\right\}$ is treated in the same way, using $q<n$. In the remaining region we have $|y-a|\ge\frac{|a-b|}2$ and $|y-a|\le|y-b|+|a-b|\le3|y-b|$, hence
$$\int_{\mathbb R^n\setminus({\mathcal A_1}\cup {\mathcal A_2})}\frac{\mathrm dy}{(\mu+|y-a|)^p(\mu+|y-b|)^q}\le3^q\int_{\left\{|y-a|\ge\frac{|a-b|}2\right\}}\frac{\mathrm dy}{|y-a|^{p+q}}=C|a-b|^{n-p-q},$$
where we used $p+q>n$; since $|a-b|\ge\frac d2$ and $n-p-q<0$, this is at most $Cd^{n-p-q}$.
\end{proof}

\begin{lemma}\label{removable}
Let $V\in C\left(\overline{\mathbb R^N_+}\right)$ and $W\in C\left(\partial\mathbb R^N_+\right)$, and let $\chi\in C^2\left(\mathbb R^N_+\right)\cap C^1\left(\overline{\mathbb R^N_+}\setminus\Gamma\right)$ satisfy
$$\Delta\chi+V\chi=0\quad\mbox{in }\mathbb R^N_+,\qquad\partial_{x_N}\chi+W\chi=0\quad\mbox{on }\partial\mathbb R^N_+\setminus\Gamma.$$
Assume that $|\chi|\le C\left(1+\delta^{-a}\right)$ in $B_{2\rho}(0)$ for some $a\in\left[0,\frac{N-3}2\right]$. Then $\chi\in H^1_{\mathrm{loc}}\left(\overline{\mathbb R^N_+}\right)$, its trace belongs to $L^2_{\mathrm{loc}}\left(\partial\mathbb R^N_+\right)$, and
\begin{equation}\label{weakform}
\int_{\mathbb R^N_+}\nabla\chi\cdot\nabla\psi=\int_{\mathbb R^N_+}V\chi\psi+\int_{\partial\mathbb R^N_+}W\chi\psi\qquad\mbox{for all }\psi\in C^\infty_c\left(\overline{\mathbb R^N_+}\right),
\end{equation}
that is, $\chi$ is a weak solution in the whole $\overline{\mathbb R^N_+}$, including $\Gamma$.
\end{lemma}

\begin{proof}
By the proof of Lemma \ref{tube}, the set $\{\delta<t\}\cap B_{2\rho}(0)$ has measure at most $Ct^{N-1}$, and its intersection with $\partial\mathbb R^N_+$ has $(N-1)$-dimensional measure at most $Ct^{N-2}$. Since $2a\le N-3<N-2$, it follows that $\chi\in L^2_{\mathrm{loc}}\left(\overline{\mathbb R^N_+}\right)$ and $\chi\in L^2_{\mathrm{loc}}\left(\partial\mathbb R^N_+\right)$.

Fix a nondecreasing function $\eta\in C^\infty(\mathbb R)$ with $\eta=0$ in $(-\infty,1]$ and $\eta=1$ in $[2,+\infty)$, and set $\eta_\varepsilon(x):=\eta\left(\frac{\delta(x)}\varepsilon\right)$ for $\varepsilon\in\left(0,\frac\rho4\right)$. Then $\eta_\varepsilon$ is Lipschitz continuous, it vanishes in a neighborhood of $\Gamma$, $0\le\eta_\varepsilon\le1$, $\eta_\varepsilon\nearrow1$ in $\overline{\mathbb R^N_+}\setminus\Gamma$ as $\varepsilon\searrow0$, and
$$|\nabla\eta_\varepsilon|\le\frac C\varepsilon\chi_{\{\varepsilon\le\delta\le2\varepsilon\}}.$$
For any Lipschitz function $\varphi$ with compact support in $\overline{\mathbb R^N_+}\setminus\Gamma$, an integration by parts gives
\begin{equation}\label{weakaway}
\int_{\mathbb R^N_+}\nabla\chi\cdot\nabla\varphi=\int_{\mathbb R^N_+}V\chi\varphi+\int_{\partial\mathbb R^N_+}W\chi\varphi.
\end{equation}
Let $\zeta\in C^\infty_c\left(\overline{\mathbb R^N_+}\right)$ with $0\le\zeta\le1$. Choosing $\varphi=\chi\zeta^2\eta_\varepsilon^2$ in \eqref{weakaway} and using Young's inequality, we get
$$\int_{\mathbb R^N_+}|\nabla\chi|^2\zeta^2\eta_\varepsilon^2\le4\int_{\mathbb R^N_+}\chi^2|\nabla(\zeta\eta_\varepsilon)|^2+2\int_{\mathbb R^N_+}|V|\chi^2\zeta^2+2\int_{\partial\mathbb R^N_+}|W|\chi^2\zeta^2.$$
The last two integrals are finite and independent of $\varepsilon$, and so is the contribution of $\nabla\zeta$ to the first one, while
$$\int_{\mathbb R^N_+}\chi^2\zeta^2|\nabla\eta_\varepsilon|^2\le\frac C{\varepsilon^2}\int_{\{\varepsilon\le\delta\le2\varepsilon\}\cap B_{2\rho}(0)}\left(1+\delta^{-2a}\right)\le C\varepsilon^{N-3-2a}\le C,$$
because $2a\le N-3$. Letting $\varepsilon\to0$, by monotone convergence we get $\zeta\nabla\chi\in L^2\left(\mathbb R^N_+\right)$. Since $\chi$ is of class $C^1$ in the open set $\mathbb R^N_+$, its distributional gradient coincides with the pointwise one, hence $\chi\in H^1_{\mathrm{loc}}\left(\overline{\mathbb R^N_+}\right)$.

Finally, let $\psi\in C^\infty_c\left(\overline{\mathbb R^N_+}\right)$ and choose $\varphi=\psi\eta_\varepsilon$ in \eqref{weakaway}. As $\varepsilon\to0$, by dominated convergence the integrals involving $\eta_\varepsilon\nabla\psi$, $V\chi\psi\eta_\varepsilon$ and $W\chi\psi\eta_\varepsilon$ converge to the corresponding integrals in \eqref{weakform}, while
\begin{eqnarray*}
\left|\int_{\mathbb R^N_+}\psi\nabla\chi\cdot\nabla\eta_\varepsilon\right|&\le&C\|\nabla\chi\|_{L^2(\mathrm{supp}\,\psi\cap\{\delta\le2\varepsilon\})}\left(\frac1{\varepsilon^2}\left|\{\delta\le2\varepsilon\}\cap B_{2\rho}(0)\right|\right)^\frac12\\
&\le&C\varepsilon^\frac{N-3}2\|\nabla\chi\|_{L^2(\mathrm{supp}\,\psi\cap\{\delta\le2\varepsilon\})},
\end{eqnarray*}
which tends to $0$, since $N\ge3$, $\nabla\chi\in L^2_{\mathrm{loc}}\left(\overline{\mathbb R^N_+}\right)$ and $|\{\delta\le2\varepsilon\}|\to0$. This proves \eqref{weakform}.
\end{proof}

\section*{Use of AI tools}
During the preparation of this work, the authors used Claude, a large language model developed by Anthropic, as an assistant for writing and checking. In particular, the tool was used to revise the presentation (notation, layout of the formulas, organization of some proofs and language), to check the bibliographic references and the description of the results quoted in the Introduction, and to point out and correct some inaccuracies in the estimates. Moreover, the unified treatment of all the dimensions $N\ge3$ with a single choice of weighted norms, which extends to $N\ge4$ the argument used by the authors for $N=3$ in a previous version of this work, was developed with the assistance of the tool. This concerns, in particular, Lemma \ref{weights}, the estimates of Sections \ref{seclin} and \ref{secred} for $N\ge4$, Remark \ref{remtau}, and Lemmas \ref{twopoints} and \ref{removable}, which were added in order to write out in full some arguments that were only sketched in a previous version. The authors have reviewed and edited all the content, and they take full responsibility for the content of the publication.

\end{document}